\documentclass[preprint,11pt]{elsarticle}
\usepackage[paper=a4paper,top=1.2in, bottom=1.4in, right=1.4in, left=1.5in]{geometry}

\usepackage{amssymb}
\usepackage{amsmath}

\usepackage{lineno}
\usepackage{amsthm, amssymb, amsfonts, amsmath}
\usepackage{graphicx}
\usepackage{subfigure}
\usepackage{tikz}
\usepackage{enumitem}
\usepackage{mathtools}
\usepackage{mathrsfs}
\usepackage{tikz-cd}
\usepackage{hyperref, mathabx}
\usepackage{color}

\newtheorem{theorem}{Theorem}[section] 
\newtheorem{definition}[theorem]{Definition} 
\newtheorem{lemma}{Lemma}[section] 
\newtheorem{corollary}{Corollary}[section]
\newtheorem{proposition}{Proposition}[section]
\newtheorem{remark}{Remark}[section]
\numberwithin{equation}{section}

\newtheorem{example}{Example}%
\theoremstyle{thmstylethree}%
\newtheorem{assumption}{Assumption}[section]

\newcommand{\R}{\mathbb R}
\newcommand{\K}{\mathcal K}
\newcommand{\N}{\mathcal N}
\newcommand{\Lop}{\mathcal L}
\newcommand{\Diss}{\mathcal D}
\newcommand{\Energy}{\mathcal E}
\newcommand{\dd}{\,\mathrm d}

\newcommand{\essinf}{\operatorname*{ess\,inf}}
\DeclareMathOperator{\BUC}{BUC}
\DeclareMathOperator{\TV}{TV}

\begin{document}

\begin{frontmatter}



\title{Orbital stability and pinning of fronts in hysteretic reaction--diffusion--ODE systems}


\author[LH]{Lingling Hou\corref{cor}} 
\ead{hll67800@163.com}
\cortext[cor]{Corresponding author}

\affiliation[LH]{organization={College of Mathematics and Systems Science},
    addressline={Xinjiang University}, 
      city={Urumqi},
       postcode={830017}, 
       country={P.R. China}}

\begin{abstract}
	This paper establishes stability and pinning results for fronts in cooperative reaction--diffusion--ODE systems with smooth hysteretic kinetics on the real line. Comparison between spatial translates yields orbital Lyapunov stability of prescribed monotone fronts in a translation-order topology, with mixed-norm bounds uniform in time. Assuming a creeping front exists, comparison also provides uniform level-position tracking and transfers its logarithmic displacement to ordered perturbations. An interior balance condition yields a stationary front with a discontinuous nondiffusing component.
	The jump generates a positive Dirac mass in the equation for the profile derivative, implying coercivity of the associated quadratic form. Weighted energy estimates establish local exponential stability for perturbations preserving the branch configuration. Stationary translates trap exponential interpolations and Gaussian regularizations of the jump for all time, with trapping widths vanishing in the sharp-transition limit.
\end{abstract}


\end{frontmatter}



\section{Introduction}\label{sec:intro}
The absence of diffusion in one component of a reaction system changes both the regularity of stationary patterns and the topology in which their stability can be studied. A smooth hysteretic nullcline may support a front whose diffusing component is continuously differentiable while its nondiffusing component switches between stable branches and has a spatial jump. For such a front, a small displacement is small in an integral norm but need not be small in the supremum norm. Distinguishing stability of the profile, stability of its translation orbit, and motion of its transition region is therefore essential.

These questions belong to the broader theory of propagation and interfaces. Traveling waves arise in invasion, combustion, and nerve-conduction models \cite{AW,BLL,Barrow,Deng,GJ,HM}. Phase-plane and variational constructions of standing waves have been developed in FitzHugh--Nagumo-type systems \cite{KM,KT,CC,CELK,CT}, while nonlocal and variational interface problems provide related perspectives \cite{BFRW,AFM}. For partially diffusive systems, hysteresis permits discontinuous stationary patterns \cite{MNT,HMT,KMT,TZ21,ATZ}. Their spatial irregularity does not itself determine whether a nearby smooth transition remains pinned or travels.

The author's earlier studies of hysteretic reaction--diffusion systems constructed traveling waves using fast--slow dynamical methods~\cite{HKMT} and examined traveling waves and discontinuous stationary solutions, including a weak stability result~\cite{HZ}. For a bistable system with a discontinuous reaction law, the analysis in~\cite{HG} combines sub- and supersolutions with a contracting geometric construction to establish wave existence and stability. Related work in~\cite{Hou2026} examines relaxation oscillations, Hopf bifurcation, and spatio-temporal periodic patterns in a reaction--diffusion--ODE system. The present paper studies front stability and motion in a cooperative system with smooth kinetics, where branch selection generates the stationary jump.

The stability theory for discontinuous stationary patterns includes topologies adapted to spatial jumps~\cite{HMT} and asymptotic stability results for classes of patterns generated by hysteresis~\cite{KMT}. For general reaction--diffusion--ODE systems on bounded domains, the conditions in~\cite{CMKS} ensure the existence and stability of discontinuous stationary solutions. The analysis in~\cite{KMM2025} relates the linearized spectrum and semigroup growth to nonlinear stability and instability of bounded stationary solutions, including discontinuous profiles. The present analysis constructs a stationary front on the whole line by matching the profiles on the two stable branches. The jump contributes a trace term with a positive coefficient to the quadratic form, and translates of the front provide the stationary comparison profiles for the pinning argument.

Creeping fronts raise a separate issue. Heinze and Schweizer~\cite{HS} constructed logarithmically invading solutions near unstable stationary fronts in a competitive degenerate system. Their result motivates a careful distinction between existence of an invading trajectory and stability of a trajectory already known to exist. Cooperative comparison can control the latter: if a perturbation lies between two spatial translates of a prescribed front, it remains between the same translates for all time. A bounded-variation translation identity converts this order control into a uniform mixed-norm estimate without requiring a uniform slope bound for the nondiffusing variable. 

The first purpose of this paper is to make that stability statement precise. For a prescribed monotone creeping front, orbital Lyapunov stability is proved in a translation-order topology. The perturbed level position stays within a fixed distance of the reference level, and hence inherits its logarithmic displacement. Existence of the reference is an explicit hypothesis. The order topology is stronger than smallness in the mixed integral and supremum norm used to measure the resulting error; the theorem does not assert stability for every datum in a ball of that weaker norm.

The second purpose is to test whether the narrow-layer initial families used near a discontinuous stationary front can generate creeping. A stationary trapping argument gives a decisive answer for the families considered here. An exponential interpolation is trapped between two stationary translates at distance proportional to the logarithm of the steepness parameter divided by that parameter. A Gaussian regularization admits a still narrower stationary sandwich. These bounds hold for every time and prevent unbounded drift in both families. These estimates distinguish narrow-layer regularization from unbounded creeping motion. Strictly positive outer-branch derivatives are central to this comparison. 

The third purpose is to give a direct local stability criterion for the fixed stationary front. Matching scalar first integrals produces a positive interface measure in the equation for its derivative. This identity implies a coercive quadratic form. A weighted symmetrization then transfers coercivity to the coupled linearized system, and a nonlinear energy estimate yields exponential decay for localized perturbations small in both component supremum norms. The resulting analysis separates an order-based stability theorem for a given moving front, a global pinning mechanism for explicit regularizations, and a coercive stability theorem for a fixed branch configuration. 

\subsection{Problem setting}
Consider
\begin{equation}\label{eq:main}
	u_t=u_{xx}+f(u,v),\qquad v_t=g(u,v),\qquad x\in\R,\ t>0.
\end{equation}
The endstates of interest are
\begin{equation}\label{eq:ends}
	(u,v)(-\infty)=(0,0),\qquad
	(u,v)(+\infty)=(\bar u,\bar v),\qquad \bar u,\bar v>0.
\end{equation}

\begin{assumption}[Kinetics and branches]\label{ass:kinetics}
	The assumptions imposed on $f$ and $g$ are stated below.	
	\begin{enumerate}
		\item[(H1)] There is a compact rectangle
		\(\K=[u_\ell,u_r]\times[v_\ell,v_r]\), with
		\(u_\ell<0<\bar u<u_r\) and \(v_\ell<0<\bar v<v_r\),
		such that \(f,g\) are \(C^3\) on a neighborhood of \(\K\).
		On \(\K\),
		\begin{equation}\label{eq:cooperative}
			f_v>0,\qquad g_u>0,\qquad f_u<0.
		\end{equation}
		The rectangle is invariant in the sense that
		\begin{equation}\label{eq:inward}
			\begin{aligned}
				f(u_\ell,v)&\ge0, & f(u_r,v)&\le0 &&(v_\ell\le v\le v_r),\\
				g(u,v_\ell)&\ge0, & g(u,v_r)&\le0 &&(u_\ell\le u\le u_r).
			\end{aligned}
		\end{equation}
		\item[(H2)] The nullcline of \(g\) is described by an N-shaped function
		\(u=\Gamma(v)\), with \(\Gamma\in C^3([v_\ell,v_r])\), and
		\(\operatorname{sgn}g(u,v)=\operatorname{sgn}(u-\Gamma(v))\) on \(\K\).
		There are precisely two simple folds \(v_-<v_+\), with 		\(\Gamma''(v_-)<0<\Gamma''(v_+)\). Set
		\(u_-=\Gamma(v_-)\), \(u_+=\Gamma(v_+)\), and assume
		\[
		0<u_+<u_C<u_-<\bar u,\qquad
		0<v_-<v_C<v_+<\bar v.
		\]
		The inverse branches are continuous on
		\[
		h_L:[u_\ell,u_-]\to[v_\ell,v_-],\qquad
		h_R:[u_+,u_r]\to[v_+,v_r],
		\]
		and \(h_C:(u_+,u_-)\to(v_-,v_+)\).
		They are \(C^3\) away from the folds, with \(h_L',h_R'>0\) and \(h_C'<0\). On these branches, \(g_v<0\) for \(L,R\), and \(g_v>0\) for \(C\).
		\item[(H3)] The only simultaneous zeros of \(f\) and \(g\) in \(\K\) are
		\((0,0)\), \((u_C,v_C)\), and \((\bar u,\bar v)\), where
		\[
		h_L(0)=0,\qquad h_C(u_C)=v_C,\qquad h_R(\bar u)=\bar v.
		\]
		For the spatially homogeneous kinetic ODE \(\dot u=f(u,v)\), \(\dot v=g(u,v)\), the first and last equilibria are hyperbolic asymptotically stable, and the middle equilibrium is a hyperbolic saddle.
	\end{enumerate}
\end{assumption}
The branch domains in (H2) specify only the portions of the nullcline needed in \(\K\). No differentiability of an inverse branch at a fold is assumed. Along the nullcline, \begin{equation}\label{eq:branch-derivative}
	g_v(\Gamma(v),v)=-g_u(\Gamma(v),v)\Gamma'(v),\qquad
	h_j'(u)=-\frac{g_u(u,h_j(u))}{g_v(u,h_j(u))}.
\end{equation}
Thus the signs of \(g_v\) follow from the geometry of \(\Gamma\), rather
than from the sign of \(g\) off the nullcline.

Define the reduced reactions and their potentials by
\begin{equation}\label{eq:potentials}
	\begin{aligned}
		F_L(r)&=f(r,h_L(r)), & P_L(r)&=-\int_0^r F_L(s)\dd s,\\
		F_R(r)&=f(r,h_R(r)), & P_R(r)&=\int_r^{\bar u}F_R(s)\dd s.
	\end{aligned}
\end{equation}
The left expressions are used on \([0,u_-]\), and the right expressions on \([u_+,\bar u]\). Set
\begin{equation}\label{eq:balance}
	Q(r)=P_R(r)-P_L(r),\qquad u_+\le r\le u_-.
\end{equation}

\begin{assumption}[Balance criterion]\label{ass:balance}
	The endpoint inequalities
	\begin{equation}\label{eq:balance-endpoints}
		Q(u_-)<0<Q(u_+)
	\end{equation}
	hold. This assumption will also be denoted by (H4).
\end{assumption}

\subsection{Main results}
For perturbations define
\[
\N(p,q)=\|p\|_2+\|q\|_2+\|p\|_\infty+\|q\|_\infty,
\]
where all norms are over \(\R\). Let \(\eta(y)=\pi^{-1/2}e^{-y^2}\) and \(\eta_\lambda(x)=\lambda\eta(\lambda x)\).

The principal result concerns stability of a prescribed moving front.
Set \(\mathsf T_hZ(x)=Z(x+h)\); inequalities between pairs are
componentwise almost everywhere.

\begin{definition}[Creeping front]
	\label{def:creeping}
	Let \(Z_c=(U_c,V_c)\) be a global solution of \eqref{eq:main} taking values in \(\K\), with both components nondecreasing in space and with endstates \eqref{eq:ends} for every \(t\ge0\).
	Fix \(\theta\in(0,\bar v)\), and suppose that \(V_c(\cdot,t)\) is continuous and strictly increasing for every \(t\ge0\). Denote its unique \(\theta\)-level position by \(X_c(t)\),
	so that
	\[
	V_c(X_c(t),t)=\theta.
	\]
	
	The solution \(Z_c\) is called a \emph{creeping front at level \(\theta\)} if there exist constants \(\lambda_c>0, 0<K_1\le K_2\) independent of time, such that
	\begin{equation}
		\label{eq:creeping-reference}
		K_1\log\left(1+\frac{t}{\lambda_c}\right)
		\le
		\bigl|X_c(t)-X_c(0)\bigr|
		\le
		K_2\log\left(1+\frac{t}{\lambda_c}\right),
		\qquad t\ge0.
	\end{equation}
	Thus the definition specifies logarithmic displacement at the chosen level.
\end{definition}

\begin{theorem}[Stability of a prescribed creeping front]
	\label{thm:creeping-summary}
	Suppose that Assumption~\ref{ass:kinetics} holds. Let \(Z_c=(U_c,V_c)\) be a prescribed creeping front at level \(\theta\) in the sense of Definition~\ref{def:creeping},
	with \(U_c(0)\in W^{1,\infty}(\R)\).
	
	Let \(a\ge0\) and \(\zeta\in\R\) be fixed constants, independent of time. The parameter \(\zeta\) specifies the reference spatial shift, and \(a\) denotes the half-width of the translation-order neighborhood centered at \(\mathsf T_\zeta Z_c(0)\).
	
	If a nondecreasing initial datum \(W_0=(u_0,v_0)\) satisfies 
	\[
	Z_c(x+\zeta-a,0)
	\le W_0(x)
	\le Z_c(x+\zeta+a,0)
	\qquad\text{for almost every }x\in\R,
	\]
	then the corresponding solution \(W=(u,v)\) satisfies
	\[
	Z_c(x+\zeta-a,t)
	\le W(x,t)
	\le Z_c(x+\zeta+a,t),
	\qquad t\ge0,
	\]
	and
	\[
	\sup_{t\ge0}
	\left(
	\|u(t)-\mathsf T_\zeta U_c(t)\|_\infty
	+
	\|v(t)-\mathsf T_\zeta V_c(t)\|_2
	\right)
	\le Ma+\sqrt{2}\,\bar v\sqrt{a},
	\]
	where \(M\) is independent of time.
	
	If the perturbed \(\theta\)-level \(X_W(t)\) is uniquely defined, then
	\[
	|X_W(t)-X_c(t)+\zeta|\le a,
	\qquad t\ge0,
	\]
	and
	\[
	\begin{aligned}
		K_1\log\left(1+\frac{t}{\lambda_c}\right)-2a
		&\le \bigl|X_W(t)-X_W(0)\bigr|\\
		&\le K_2\log\left(1+\frac{t}{\lambda_c}\right)+2a,
		\qquad t\ge0.
	\end{aligned}
	\]
	Consequently, the prescribed creeping front is orbitally Lyapunov stable in the translation-order topology, conditional on the existence of \(Z_c\).
\end{theorem}

The stationary construction, local coercive stability, and finite-time regularization estimates are collected in the following supporting result.

\begin{theorem}\label{thm:main}
	Under Assumptions~\ref{ass:kinetics} and \ref{ass:balance}, the following statements hold.
	\begin{enumerate}
		\item[(1)] There exists a unique \(u_*\in(u_+,u_-)\) satisfying \(Q(u_*)=0\) such that there is a monotone stationary front \((u_s,v_s)\), unique up to translation among increasing fronts with one switch from \(h_L\) to \(h_R\).
		After normalization \(u_s(0)=u_*\),
		\begin{equation}\label{eq:stationary-branches}
			v_s(x)=h_L(u_s(x))\quad(x<0),\qquad
			v_s(x)=h_R(u_s(x))\quad(x>0).
		\end{equation}
		It satisfies \eqref{eq:ends},
		\(u_s\in C^1(\R)\cap W^{2,\infty}(\R)\), \(u_s'>0\),
		and \(u_s'\in H^1(\R)\).
		\item[(2)] There are \(\delta,C,\omega>0\) such that every \(\K\)-valued datum
		\((u_s+p_0,v_s+q_0)\), with \(p_0\in\BUC(\R)\cap L^2(\R)\),
		\(q_0\in L^2(\R)\cap L^\infty(\R)\), and \(\N(p_0,q_0)\le\delta\), generates a global solution satisfying
		\begin{equation}\label{eq:main-stability}
			\N(u(t)-u_s,v(t)-v_s)
			\le C e^{-\omega t}\N(p_0,q_0),\qquad t\ge0.
		\end{equation}
		The solution remains in stable-branch neighborhoods on the two fixed half-lines.
		\item[(3)] For the regularized data
		\begin{equation}\label{eq:mollified-data}
			u_0^\lambda=u_s,\qquad v_0^\lambda=\eta_\lambda*v_s,
		\end{equation}
		and every fixed \(T<\infty\), there is \(C_T\), independent of \(\lambda\ge1\), such that
		\begin{equation}\label{eq:main-finite}
			\sup_{0\le t\le T}\|u^\lambda(t)-u_s\|_\infty\le C_T\lambda^{-1},\qquad
			\sup_{0\le t\le T}\|v^\lambda(t)-v_s\|_2\le C_T\lambda^{-1/2}.
		\end{equation}
		For each \(\theta\in(h_L(u_*),h_R(u_*))\), the level 		\(v^\lambda(X_\theta^\lambda(t),t)=\theta\) is uniquely defined.
		For \(\lambda\ge\lambda_T\),
		\begin{equation}\label{eq:main-level}
			\sup_{0\le t\le T}\bigl(|X_\theta^\lambda(t)|+
			|\dot X_\theta^\lambda(t)|\bigr)\le C_T\lambda^{-1}.
		\end{equation}
		Here \(C_T\) and \(\lambda_T\) may depend on \(T\) and \(\theta\).
	\end{enumerate}
\end{theorem}

Theorem~\ref{thm:main}(2) concerns the fixed stationary front in its specified intersection norm. A separate comparison result determines the all-time behavior of the two narrow-layer families.

\begin{theorem}[Pinning of the narrow-layer families]\label{thm:pinning-summary}
	Under Assumptions~\ref{ass:kinetics} and \ref{ass:balance}, the exponential family \eqref{eq:exponential-bridge} and the Gaussian family \eqref{eq:mollified-data} satisfy, for all sufficiently large \(\lambda\), 
	\[
	W_s(x-a_\lambda)\le W^\lambda(x,t)\le W_s(x+a_\lambda),\qquad t\ge0,
	\]
	where $W_s=(u_s,v_s)$, $W^\lambda=(u^\lambda, v^\lambda)$,
	\[
	a_\lambda=\frac{2\log\lambda}{\lambda}
	\quad\hbox{for the exponential family},\qquad
	a_\lambda=\frac{2\sqrt{\log\lambda}}{\lambda}
	\quad\hbox{for the Gaussian family}.
	\]
	Every level in the stationary jump interval stays within \([-a_\lambda,a_\lambda]\), and the uniform mixed-norm estimate \eqref{eq:pinning-norm} holds. Neither family yields unbounded
	logarithmic invasion.
\end{theorem}

Theorems~\ref{thm:creeping-summary} and \ref{thm:pinning-summary} concern different logical questions. The first proves stability once a creeping solution has been constructed; the second prevents using the indicated regularizations to construct such a solution. Translation-order
smallness does not follow from smallness in \(L^\infty\times L^2\) alone. Theorem~\ref{thm:main}(3) additionally quantifies finite-time shape errors; its time-dependent constants are not used to prove any all-time displacement law. 

\paragraph{Organization of the paper.}
Section~\ref{sec:wp} defines bounded mild solutions and establishes global well-posedness and comparison. Section~\ref{sec:order} proves Theorem~\ref{thm:creeping-summary} by establishing stability in the translation-order topology and deriving uniform mixed-norm estimates and bounds on the front position.
Section~\ref{sec:stationary} proves Theorem~\ref{thm:main} by constructing the stationary front, using coercivity to establish its local exponential stability, and deriving finite-time estimates for regularized transition layers. A cubic example illustrates the construction. The section also gives a conditional criterion for logarithmic drift.
Section~\ref{sec:pinning} proves Theorem~\ref{thm:pinning-summary}, which establishes pinning for all time for the exponential bridge and the Gaussian regularization. Section~\ref{sec:discussion} addresses the remaining existence and stability questions, and Appendix~\ref{app:comparison} provides the weak comparison arguments.

\section{Preliminary}\label{sec:wp}
This section establishes global well-posedness, invariance of \(\K\), and comparison for bounded mild solutions of \eqref{eq:main}.
The heat-kernel representation provides the basis for the uniform gradient bound and the finite-time estimates for regularized layers. Comparison propagates the bounds between translates used to prove creeping-front stability in Section~\ref{sec:order} and stationary pinning in Section~\ref{sec:pinning}.

Throughout the paper, \(S(t)\) stands for the heat semigroup on \(\R\), with kernel 
\(G_t(x)=(4\pi t)^{-1/2}e^{-x^2/(4t)}\). 

\begin{definition}\label{def:mild}
	For \(u_0\in\BUC(\R)\) and \(v_0\in L^\infty(\R)\), a bounded mild solution on \([0,T]\) is a pair
	\[
	u\in C([0,T];\BUC(\R)),\qquad
	v\in C^1([0,T];L^\infty(\R))
	\]
	satisfying
	\begin{equation}\label{eq:mild}
		\begin{aligned}
			u(t)&=S(t)u_0+\int_0^t S(t-s)f(u(s),v(s))\dd s,\\
			v(t)&=v_0+\int_0^t g(u(s),v(s))\dd s.
		\end{aligned}
	\end{equation}
	The second identity is an identity in \(L^\infty\) and holds for almost every \(x\) after choosing representatives. Spatial continuity of \(v\) is not required.
\end{definition}

\begin{proposition}\label{prop:wp}
	Under Assumption~\ref{ass:kinetics}, every \(\K\)-valued initial pair in \(\BUC\times L^\infty\) has a unique global bounded mild solution. The solution remains in \(\K\), solves \eqref{eq:main} in distributions, and 	depends locally Lipschitz continuously on the data in the supremum norm. If two initial pairs are ordered componentwise, the corresponding solutions remain ordered. In particular, nondecreasing initial profiles remain nondecreasing.
\end{proposition}
\begin{proof}
	Denote
	\[
	W_\ell=(u_\ell,v_\ell),\qquad W_r=(u_r,v_r).
	\]
	Let \(\Pi_\K\) be the coordinatewise projection onto \(\K\), given by
	\[
	\Pi_\K(p,q)=
	\bigl(
	\min\{u_r,\max\{u_\ell,p\}\},
	\min\{v_r,\max\{v_\ell,q\}\}
	\bigr).
	\]
	Define
	\[
	\widehat f=f\circ\Pi_\K,\qquad
	\widehat g=g\circ\Pi_\K,\qquad
	\widehat R=(\widehat f,\widehat g).
	\]
	Since \(f\) and \(g\) are \(C^1\) on a neighborhood of the compact rectangle \(\K\), these extensions are globally Lipschitz. The coordinate projections are nondecreasing, so the cooperative inequalities in (H1) imply that \(\widehat f(p,\cdot)\) and 	\(\widehat g(\cdot,q)\) are nondecreasing on \(\R\) for each fixed
	\(p\) and \(q\), respectively. Choose \(L>0\) such that each extended reaction satisfies the Lipschitz bound
	\[
	|\widehat f(p,q)-\widehat f(\widetilde p,\widetilde q)|
	\le L\bigl(|p-\widetilde p|+|q-\widetilde q|\bigr),
	\]
	and likewise for \(\widehat g\).
	
	Let \(S(t)\) be the heat semigroup and put \(E(t)(p,q)=(S(t)p,q)\). For \(T>0\), use the Banach space
	\[
	\mathcal X_T=C\bigl([0,T];\BUC(\R)\times L^\infty(\R)\bigr),
	\qquad
	\|W\|_{\mathcal X_T}
	=\sup_{0\le t\le T}
	\bigl(\|u(t)\|_\infty+\|v(t)\|_\infty\bigr).
	\]
	The mild map for the extended system is
	\[
	\mathcal A_{W_0}(W)(t)
	=E(t)W_0+\int_0^t E(t-s)\widehat R(W(s))\,ds.
	\]
	
	To check that \(\mathcal A_{W_0}\) maps \(\mathcal X_T\) into itself, consider the heat potential of
	\(h\in C([0,T];L^\infty(\R))\). For each \(\tau>0\), convolution with the heat kernel maps \(L^\infty\) into \(\BUC\), since
	\[
	\|S(\tau)h(\cdot+y)-S(\tau)h\|_\infty
	\le \|G_\tau(\cdot+y)-G_\tau\|_1\,\|h\|_\infty
	\longrightarrow 0
	\quad\text{as }y\to0.
	\]
	For \(t>0\), the truncated integral \(\int_0^{t-\varepsilon}S(t-s)h(s)\,ds\) therefore belongs to
	\(\BUC\). The omitted part has supremum norm at most \(\varepsilon\sup_{0\le s\le T}\|h(s)\|_\infty\), so the full potential belongs to \(\BUC\) as well. To obtain continuity at \(t_0>0\), truncate both potentials at \(t_0-\varepsilon\) for \(t\) close to \(t_0\). On this common interval the heat kernels
	vary continuously in \(L^1\), and the two omitted tails have norms bounded by a constant times \(\varepsilon\). Continuity at \(t=0\) follows from
	\[
	\left\|\int_0^t S(t-s)h(s)\,ds\right\|_\infty
	\le t\sup_{0\le s\le T}\|h(s)\|_\infty.
	\]
	Together with the strong continuity of \(S(t)\) on \(\BUC\), this proves the required regularity of the first component. The second component is the time integral of a continuous \(L^\infty\)-valued function, so the resulting solution satisfies \(v\in C^1([0,T];L^\infty(\R))\).
	
	The heat semigroup is a contraction in the supremum norm. The reaction estimates consequently give
	\[
	\|\mathcal A_{W_0}(W)-\mathcal A_{W_0}(\widetilde W)\|_{\mathcal X_T}
	\le 2LT\|W-\widetilde W\|_{\mathcal X_T}.
	\]
	The contraction mapping theorem gives a unique mild solution on any interval with \(2LT<1\). The same time step applies at each restart because \(L\) is global. Splitting the integrals at the restart time and using the semigroup law shows that the successive solutions satisfy the original mild formula on their union. This constructs the extended solution for all \(t\ge0\).
	
	For comparison, define
	\[
	B(p,q)=\bigl(\widehat f(p,q)+Lp,\,
	\widehat g(p,q)+Lq\bigr).
	\]
	The Lipschitz bound yields, for \(p'\ge p\),
	\[
	\widehat f(p',q)+Lp'-\widehat f(p,q)-Lp\ge0.
	\]
	The same argument gives monotonicity of the second component of \(B\) in \(q\). The off-diagonal monotonicity established above then shows that \(B\) is order preserving for the componentwise order.
	
	The extended solution satisfies the shifted mild formula
	\[
	\Phi_{W_0}(W)(t)
	=e^{-Lt}E(t)W_0
	+\int_0^t e^{-L(t-s)}E(t-s)B(W(s))\,ds
	=W(t).
	\]
	Indeed, substitute the mild formula into the \(LW(s)\) term in the integral. The semigroup law and Fubini's theorem reduce the resulting time integrals to \(\int_r^t Le^{-L(t-s)}\,ds=1-e^{-L(t-r)}\), which recovers \(\mathcal A_{W_0}(W)(t)\). The map \(\Phi_{W_0}\) is a contraction when \(3LT<1\), since the added term \(LW\) contributes at most \(LT\) to the contraction bound.
	
	Positivity of \(E(t)\) and monotonicity of \(B\) yield that if
	\[
	W_{1,0}\le W_{2,0} \ \text{and}\  Y_1(t)\le Y_2(t),
	\]
	then
	\[
	\Phi_{W_{1,0}}(Y_1)(t)\le\Phi_{W_{2,0}}(Y_2)(t).
	\]
	Here and below the inequalities hold componentwise almost everywhere in space for each time. Start the two Picard iterations from the constant-in-time paths \(W_{1,0}\) and 	\(W_{2,0}\). The displayed implication preserves their order at every iteration. Passing to the limits in \(\mathcal X_T\) proves comparison on the short interval, and restarting proves comparison for all time.
	
	The inward conditions \eqref{eq:inward} give \(\widehat R(W_\ell)\ge0\) and \(\widehat R(W_r)\le0\).
	Since \(E(t)\) preserves spatial constants, 
	\[
	\Phi_{W_\ell}(W_\ell)(t)
	=W_\ell+\frac{1-e^{-Lt}}{L}\widehat R(W_\ell)
	\ge W_\ell,
	\qquad
	\Phi_{W_r}(W_r)(t)
	=W_r+\frac{1-e^{-Lt}}{L}\widehat R(W_r)
	\le W_r.
	\]
	If \(W_\ell\le W_0\le W_r\) and \(W_\ell\le Y(t)\le W_r\), 	the order property of the map gives
	\[
	W_\ell
	\le\Phi_{W_\ell}(W_\ell)(t)
	\le\Phi_{W_0}(Y)(t)
	\le\Phi_{W_r}(W_r)(t)
	\le W_r.
	\]
	Thus the Picard iteration from \(W_0\) stays in this order interval, as does its limit. Repeating the argument on successive intervals proves invariance of \(\K\). The constructed solution is therefore globally bounded and satisfies \eqref{eq:mild} with the original reactions.
	
	For two solutions with \(\K\)-valued data, set 
	\[
	D(t)=\|u_1(t)-u_2(t)\|_\infty+\|v_1(t)-v_2(t)\|_\infty.
	\]
	Subtracting the two mild formulas and using the contraction bound for \(S(t)\) yields
	\[
	D(t)\le D(0)+2L\int_0^t D(s)\,ds.
	\]
	Gronwall's inequality gives \(\sup_{0\le t\le T}D(t)\le e^{2LT}D(0)\) for every finite 	\(T\). This proves Lipschitz dependence on the data and uniqueness among \(\K\)-valued solutions. For any other mild 	solution with the same data, continuity in the supremum norm places its values in a compact rectangular neighborhood of \(\K\) for a short time. The same difference estimate, 	with the Lipschitz constant on that neighborhood, gives equality there. Restarting at a time of equality extends uniqueness throughout the common interval of existence.
	
	For the distributional formulation, take a smooth test function \(\varphi\) compactly supported in
	\(\R\times[0,\infty)\). For \(t\ge s\), the heat semigroup identity gives
	\[
	-\frac{d}{dt}\bigl[S(t-s)\varphi(\cdot,t)\bigr]
	=S(t-s)(-\varphi_t-\varphi_{xx})(\cdot,t).
	\]
	Integrating this identity from \(s\) to infinity and using 	the symmetry of the heat kernel in the mild formula gives
	\[
	\begin{aligned}
		\int_0^\infty\!\!\int_\R
		u(-\varphi_t-\varphi_{xx})\,dx\,dt
		&=
		\int_\R u_0(x)\varphi(x,0)\,dx\\
		&\quad+
		\int_0^\infty\!\!\int_\R f(u,v)\varphi\,dx\,dt.
	\end{aligned}
	\]
	The interchange of integrals follows from boundedness of the reactions and the \(L^1\) contraction bound for \(S(t)\). The time-integrated ODE gives \(v_t=g(u,v)\) in \(L^\infty(\R)\), and hence also in distributions.
	
	Finally, for each \(h>0\), the translated pair 	\(W(x+h,t)\) solves the same system with translated data.
	If the initial profiles are nondecreasing, comparison yields \(W(x,t)\le W(x+h,t)\) for every \(t\ge0\) and almost every \(x\). This implies pointwise monotonicity for the continuous \(u\)-component. For the \(v\)-component, convolution with a nonnegative mollifier preserves every positive-translation inequality. The mollified profiles are therefore nondecreasing, and their almost everywhere limit has a nondecreasing representative.
\end{proof}

The same integral estimates give, whenever the initial difference belongs to \(L^p(\R)^2\),
\begin{equation}\label{eq:Lp-dependence}
	\|u(t)-\widetilde u(t)\|_p+\|v(t)-\widetilde v(t)\|_p
	\le e^{L t}\bigl(\|u_0-\widetilde u_0\|_p+
	\|v_0-\widetilde v_0\|_p\bigr),\quad 1\le p\le\infty,
\end{equation}
with \(L\) depending only on the Lipschitz constants on \(\K\). For \(p=\infty\) the data are understood in the solution class above. No spatial smoothing of the ODE component is asserted.

\section{Stability of prescribed creeping fronts}\label{sec:order}
This section proves the principal stability theorem. A prescribed monotone creeping front is compared with its exact spatial translates, which gives uniform control of the entire perturbed trajectory. The argument first
specifies the perturbation topology, then proves the nonlinear error bound and the level-position estimate.

\subsection{Translation-order neighborhoods}
For a pair \(Z=(U,V)\), define
\[
\mathsf T_hZ(x)=Z(x+h),\qquad h\in\R.
\]
All inequalities between pairs are componentwise and hold almost everywhere. Let \(\mathfrak F\) consist of bounded nondecreasing profiles with endstates \((0,0)\) and \((\bar u,\bar v)\), whose first component belongs to \(\BUC(\R)\).

\begin{definition}[Translation-order distance]\label{def:order-distance}
	For \(W,Z\in\mathfrak F\), set
	\begin{equation}\label{eq:order-distance}
		d_{\mathrm o}(W,Z)=\inf\{\delta\ge0:
		\mathsf T_{-\delta}Z\le W\le\mathsf T_\delta Z\},
		\qquad \inf\varnothing=+\infty.
	\end{equation}
	The distance between spatial translation orbits is
	\begin{equation}\label{eq:orbital-order-distance}
		d_{\mathrm{orb}}(W,Z)=\inf_{\zeta\in\R}
		d_{\mathrm o}(W,\mathsf T_\zeta Z).
	\end{equation}
	Thus \(d_{\mathrm{orb}}(W,Z)<\delta\) means that \(W\) is trapped between two 	translates of one translate of \(Z\), with half-width less than \(\delta\).
\end{definition}
The function \(d_{\mathrm o}\) is an extended metric on profiles modulo almost-everywhere equality. Indeed, the trapping inequalities are symmetric after translation, and composing two pairs of inequalities proves the
triangle inequality. If the infimum is zero, translation continuity in \(L^1_{\mathrm{loc}}\) shows that the two profiles agree almost everywhere. The quantity \(d_{\mathrm{orb}}\) is the corresponding orbital pseudodistance; its zero sets are not needed to identify a unique phase.

\subsection{Uniform estimates and nonlinear orbital stability}
\begin{lemma}[A uniform gradient bound]\label{lem:uniform-gradient}
	Let \((U,V)\) be any global solution taking values in \(\K\), with \(U(0)\in W^{1,\infty}(\R)\). There is a constant \(M\), depending on \(\K\), \(\sup_\K|f|\), and \(\|U_x(0)\|_\infty\), such that
	\[
	\sup_{t\ge0}\|U_x(t)\|_\infty\le M.
	\]
	No spatial derivative bound for \(V\) is needed.
\end{lemma}
\begin{proof}
	Set \(H(s)=f(U(s),V(s))\) and define 
	\[
	F_*=\sup_{\K}|f|,
	\qquad
	B_*=\sup_{(p,q)\in\K}|p|.
	\]
	Since the solution takes values in \(\K\), one has 	\(\|H(s)\|_\infty\le F_*\) and \(\|U(s)\|_\infty\le B_*\) for every \(s\ge0\). By splitting the time integral in \eqref{eq:mild} at \(t_0\) and using the semigroup property, one obtains
	\[
	U(t)=S(t-t_0)U(t_0)
	+\int_{t_0}^t S(t-s)H(s)\,\dd s,
	\qquad 0\le t_0<t.
	\]
	
	For \(\tau>0\), the heat kernel satisfies
	\[
	G_\tau(x)=\frac{1}{\sqrt{4\pi \tau}}e^{-x^2/(4\tau)},
	\qquad
	\partial_xG_\tau(x)=-\frac{x}{2\tau}G_\tau(x),
	\qquad
	\|\partial_xG_\tau\|_1=\frac{1}{\sqrt{\pi \tau}}.
	\]
	For \(0<\varepsilon<t-t_0\), the truncated heat potential
	\[
	P_\varepsilon(t)=\int_{t_0}^{t-\varepsilon}
	G_{t-s}*H(s)\,\dd s
	\]
	has weak spatial derivative
	\[
	\partial_xP_\varepsilon(t)=
	\int_{t_0}^{t-\varepsilon}
	(\partial_xG_{t-s})*H(s)\,\dd s.
	\]
	This identity follows by testing against a smooth compactly supported function in \(x\) and applying Fubini's theorem. The omitted part of the heat potential has supremum norm 	at most \(F_*\varepsilon\). The corresponding derivative integral is bounded by
	\[
	F_*\int_{t-\varepsilon}^t
	\|\partial_xG_{t-s}\|_1\,\dd s
	=\frac{2F_*}{\sqrt{\pi}}\sqrt{\varepsilon}.
	\]
	Thus the truncated potentials and their derivatives converge in \(L^\infty(\R)\) as \(\varepsilon\downarrow0\). Passing to 	the limit in the weak derivative identity yields
	\[
	\left\|
	\partial_x\int_{t_0}^t S(t-s)H(s)\,\dd s
	\right\|_\infty
	\le \frac{2F_*}{\sqrt{\pi}}\sqrt{t-t_0}.
	\]
	
	For \(0<t\le1\), take \(t_0=0\). Since 	\(U(0)\in W^{1,\infty}(\R)\), convolution commutes with its
	weak derivative. The \(L^\infty\) contraction property gives 
	\[
	\|\partial_x S(t)U(0)\|_\infty
	=\|S(t)U_x(0)\|_\infty
	\le \|U_x(0)\|_\infty.
	\]
	Consequently,
	\[
	\|U_x(t)\|_\infty
	\le \|U_x(0)\|_\infty+\frac{2F_*}{\sqrt{\pi}},
	\qquad 0\le t\le1.
	\]
	
	For \(t\ge1\), take \(t_0=t-1\). Differentiating the heat kernel in the initial term gives
	\[
	\|\partial_x S(1)U(t-1)\|_\infty
	\le \|\partial_xG_1\|_1\|U(t-1)\|_\infty
	\le \frac{B_*}{\sqrt{\pi}}.
	\]
	The heat potential on this unit interval contributes at most \(2F_*/\sqrt{\pi}\). Combining the two time ranges gives
	\[
	\sup_{t\ge0}\|U_x(t)\|_\infty
	\le
	\max\left\{\|U_x(0)\|_\infty,\frac{B_*}{\sqrt{\pi}}\right\}
	+\frac{2F_*}{\sqrt{\pi}}.
	\]
	The right-hand side has the stated dependence.
\end{proof}

\begin{theorem}[Orbital Lyapunov stability in translation order]\label{thm:order-stability}
	Suppose that Assumption~\ref{ass:kinetics} holds. Let \(Z_c=(U_c,V_c)\) be a prescribed global solution in
	\(\mathfrak F\), with the fixed endstates \eqref{eq:ends} and \(U_c(0)\in W^{1,\infty}(\R)\).
	Let \(W=(u,v)\) be a solution whose datum satisfies, for some \(a\ge0\) and \(\zeta\in\R\),
	\begin{equation}\label{eq:initial-order-tube}
		Z_c(x+\zeta-a,0)\le W(x,0)\le Z_c(x+\zeta+a,0).
	\end{equation}
	Then the same inequalities hold for all \(t\ge0\):
	\begin{equation}\label{eq:global-order-tube}
		Z_c(x+\zeta-a,t)\le W(x,t)\le Z_c(x+\zeta+a,t).
	\end{equation}
	Moreover,
	\begin{equation}\label{eq:order-mixed-bound}
		\sup_{t\ge0}\left(
		\|u(t)-\mathsf T_\zeta U_c(t)\|_\infty+
		\|v(t)-\mathsf T_\zeta V_c(t)\|_2\right)
		\le Ma+\sqrt2\,\bar v\sqrt a,
	\end{equation}
	where \(M\) is from Lemma~\ref{lem:uniform-gradient}.
	For nondecreasing data, the solution maps are nonexpansive:
	\begin{equation}\label{eq:order-nonexpansion}
		d_{\mathrm o}(W(t),Z_c(t))\le d_{\mathrm o}(W(0),Z_c(0)),\qquad
		d_{\mathrm{orb}}(W(t),Z_c(t))\le
		d_{\mathrm{orb}}(W(0),Z_c(0)).
	\end{equation}
	Thus every prescribed front is orbitally Lyapunov stable in the translation-order topology. No attraction or asymptotic phase is asserted.
\end{theorem}
\begin{proof}
	For each fixed \(\xi\in\R\), the heat semigroup commutes with \(\mathsf T_\xi\), and the reactions act pointwise. Consequently, \(\mathsf T_\xi Z_c\) satisfies the mild formulation of \eqref{eq:main} with initial datum \(\mathsf T_\xi Z_c(0)\).
	
	The initial inequalities \eqref{eq:initial-order-tube} place \(W(0)\) between the \(\K\)-valued profiles
	\(\mathsf T_{\zeta-a}Z_c(0)\) and \(\mathsf T_{\zeta+a}Z_c(0)\). Since \(\K\) is a rectangle, \(W(0)\) also takes values in \(\K\). Proposition~\ref{prop:wp} gives a global solution and preserves each initial inequality. Applying it first to \((\mathsf T_{\zeta-a}Z_c,W)\) and then to \((W,\mathsf T_{\zeta+a}Z_c)\) yields
	\[
	\mathsf T_{\zeta-a}Z_c(t)
	\le W(t)
	\le \mathsf T_{\zeta+a}Z_c(t),
	\qquad t\ge0.
	\]
	This is \eqref{eq:global-order-tube}.
	
	By Lemma~\ref{lem:uniform-gradient}, \(U_c(\cdot,t)\) is \(M\)-Lipschitz for every \(t\ge0\), with the same constant \(M\). Letting \(y=x+\zeta\), the first component of \eqref{eq:global-order-tube} therefore gives
	\[
	U_c(y,t)-Ma
	\le U_c(y-a,t)
	\le u(x,t)
	\le U_c(y+a,t)
	\le U_c(y,t)+Ma.
	\]
	It follows that
	\[
	\|u(t)-\mathsf T_\zeta U_c(t)\|_\infty\le Ma,
	\qquad t\ge0.
	\]
	
	To estimate the second component, let \(V\) be a bounded nondecreasing function with limits \(0\) and \(\bar v\) at \(-\infty\) and \(+\infty\), respectively. Its distributional derivative \(\nu=DV\) is a finite positive measure with \(\nu(\R)=\bar v\). Using the right-continuous representative 	of \(V\), one has
	\[
	V(x+a)-V(x)=\nu((x,x+a]),\qquad a\ge0.
	\]
	Tonelli's theorem then gives
	\begin{align}
		\int_\R \bigl(V(x+a)-V(x)\bigr)\,\dd x
		&=\int_\R\int_\R
		\mathbf 1_{\{x<y\le x+a\}}\,\dd\nu(y)\,\dd x
		\notag\\
		&=\int_\R
		\left(\int_{y-a}^{y}\dd x\right)\dd\nu(y)
		=a\bar v.
		\label{eq:BV-translation}
	\end{align}
	In the second equality, for each fixed \(y\) the set of \(x\) satisfying \(x<y\le x+a\) has length \(a\).
	
	Fix \(t\ge0\) and apply \eqref{eq:BV-translation} to \(V(x)=V_c(x+\zeta,t)\). The second component of
	\eqref{eq:global-order-tube} reads 
	\[
	V(x-a)\le v(x,t)\le V(x+a).
	\]
	Since \(V\) is nondecreasing, the positive and negative parts of the difference satisfy
	\[
	\bigl(v(x,t)-V(x)\bigr)_+
	\le V(x+a)-V(x),
	\qquad
	\bigl(v(x,t)-V(x)\bigr)_-
	\le V(x)-V(x-a).
	\]
	The integral of each right-hand side equals \(a\bar v\), using a change of variable for the second one. Hence
	\[
	\|v(t)-V\|_1\le 2a\bar v.
	\]
	The limits of \(V\) and its monotonicity give \(0\le V\le\bar v\). The same bounds hold for \(v(t)\) by the trapping inequalities. Therefore,
	\[
	\|v(t)-V\|_2^2
	\le \|v(t)-V\|_\infty\|v(t)-V\|_1
	\le 2a\bar v^2.
	\]
	Taking the square root and adding the estimate for \(u\) proves \eqref{eq:order-mixed-bound} for all \(t\ge0\).
	
	Suppose now that \(W(0)\) is nondecreasing. Proposition~\ref{prop:wp} preserves this property. The trapping inequalities also preserve the endstates \eqref{eq:ends}, since both bounding profiles have
	the same limits at each spatial infinity. Thus \(W(t)\) belongs to \(\mathfrak F\) for all \(t\ge0\).
	
	For a fixed \(\xi\in\R\), let
	\[
	\mathcal A_\xi(t)=
	\left\{\sigma\ge0:
	\mathsf T_{\xi-\sigma}Z_c(t)\le W(t)\le
	\mathsf T_{\xi+\sigma}Z_c(t)\right\}.
	\]
	The comparison argument applies to every \(\sigma\in\mathcal A_\xi(0)\), so \(\mathcal A_\xi(0)\subseteq\mathcal A_\xi(t)\). By the definition of \(d_{\mathrm o}\) and the convention \(\inf\varnothing=+\infty\),
	\[
	\begin{aligned}
		d_{\mathrm o}(W(t),\mathsf T_\xi Z_c(t))
		&=\inf\mathcal A_\xi(t)\\
		&\le\inf\mathcal A_\xi(0)
		=d_{\mathrm o}(W(0),\mathsf T_\xi Z_c(0)).
	\end{aligned}
	\]
	Setting \(\xi=0\) gives the first inequality in \eqref{eq:order-nonexpansion}. Taking the infimum over
	\(\xi\in\R\) gives the second. In particular, for every \(\epsilon>0\), 	\(d_{\mathrm{orb}}(W(0),Z_c(0))<\epsilon\) yields \(d_{\mathrm{orb}}(W(t),Z_c(t))<\epsilon\) for every \(t\ge0.\)
	This is orbital Lyapunov stability in the translation-order topology.
	
	For the mixed-norm consequence, choose \(\rho>0\) such that \(M\rho+\sqrt{2}\,\bar v\sqrt{\rho}<\epsilon\). If the initial orbital order distance is below \(\rho\), its definition gives
	a phase \(\zeta\) and an admissible radius \(a<\rho\) satisfying \eqref{eq:initial-order-tube}. Applying
	\eqref{eq:order-mixed-bound} with that fixed phase bounds the mixed-norm error by \(\epsilon\) uniformly for \(t\ge0\).
\end{proof}

\subsection{Level tracking and creeping-front stability}
\begin{corollary}[Tracking a prescribed creeping front]\label{cor:creeping-stability}
	Suppose that the prescribed solution \(Z_c\) in 	Theorem~\ref{thm:order-stability} is a creeping front in the sense of
	Definition~\ref{def:creeping}. If the perturbed \(v\)-profile is continuous and strictly increasing, its \(\theta\)-level \(X_W(t)\) obeys
	\begin{equation}\label{eq:phase-tracking}
		|X_W(t)-X_c(t)+\zeta|\le a\qquad(t\ge0).
	\end{equation}
	In particular,
	\begin{equation}
		\begin{aligned}\label{eq:inherited-logarithm}
			K_1\log(1+t/\lambda_c)-2a
			&\le|\bigl(X_W(t)-X_W(0)\bigr)|\\
			&\le K_2\log(1+t/\lambda_c)+2a.
		\end{aligned}
	\end{equation}
	This proves logarithmic displacement and orbital order stability of the perturbed trajectory, conditional on existence of the reference. 
\end{corollary}
\begin{proof}
	For \(x<X_c(t)-\zeta-a\), the upper profile in \eqref{eq:global-order-tube} is below \(\theta\); for
	\(x>X_c(t)-\zeta+a\), the lower profile is above \(\theta\). This proves \eqref{eq:phase-tracking}. Subtract the same bound at time zero and use \eqref{eq:creeping-reference} to obtain 	\eqref{eq:inherited-logarithm}.
\end{proof}

\begin{proof}[Proof of Theorem~\ref{thm:creeping-summary}]
	The all-time trapping and mixed-norm estimate follow from Theorem~\ref{thm:order-stability}. The same trapping inequalities place every uniquely defined perturbed level between 	\(X_c(t)-\zeta-a\) and \(X_c(t)-\zeta+a\). Subtracting the time-zero bounds gives the displacement estimate, as in
	Corollary~\ref{cor:creeping-stability}. Finally, \eqref{eq:order-nonexpansion} proves orbital Lyapunov stability in the stated translation-order topology.
\end{proof}

\begin{remark}[Scope of the creeping-front stability statement]\label{rem:order-scope}
	Theorem~\ref{thm:order-stability} and Corollary~\ref{cor:creeping-stability} give a complete stability proof for a prescribed creeping solution and the explicit order topology. Existence of that solution is an input, not a conclusion. Smallness in \(L^\infty\times L^2\) alone does not imply the pointwise trapping
	condition, so this is not an orbital stability theorem for every datum 	in an open ball of that mixed norm. The result also does not control instantaneous velocities or prove convergence to a unique translate.
\end{remark}

\section{Existence, stability, and regularization of stationary fronts}
\label{sec:stationary} 
This section proves Theorem~\ref{thm:main}, beginning with the construction of the stationary front by matching the scalar profiles on the two stable branches. A coercive estimate yields local exponential stability for small perturbations of the fixed branch configuration. For Gaussian regularizations of the stationary jump, heat-kernel estimates and the level equation give finite-time bounds on the profile error and on the position and velocity of the transition level.
\paragraph{Branch signs and the balance point}
\begin{lemma}\label{lem:branch-signs}
	Under Assumption~\ref{ass:kinetics},
	\begin{equation}\label{eq:branch-signs}
		F_L(u)<0\quad(0<u\le u_-),\qquad
		F_R(u)>0\quad(u_+\le u<\bar u).
	\end{equation}
	Moreover, \(F_L'(0)<0\) and \(F_R'(\bar u)<0\). The function \(Q\) is strictly decreasing on \([u_+,u_-]\).
	Thus an interior balance point exists if and only if \eqref{eq:balance-endpoints} holds, and it is unique.
\end{lemma}
\begin{proof}
	At either stable equilibrium write 	\(a_{11}=f_u\), \(a_{12}=f_v\), \(a_{21}=g_u\), and \(a_{22}=-g_v>0\).
	Hyperbolic kinetic stability implies
	\[
	\det\begin{pmatrix}a_{11}&a_{12}\\a_{21}&-a_{22}\end{pmatrix}
	=-a_{11}a_{22}-a_{12}a_{21}>0.
	\]
	Consequently \(a_{11}+a_{12}a_{21}/a_{22}<0\). By \eqref{eq:branch-derivative}, these are exactly \(F_L'(0)\) and \(F_R'(\bar u)\).
	It follows that \(F_L\) is negative just to the right of zero and \(F_R\) is positive just to the left of \(\bar u\). Any additional zero on either outer branch, including its fold endpoint, would give an equilibrium different from the three in (H3). Continuity therefore proves \eqref{eq:branch-signs} on the stated ranges.
	
	Differentiation of \eqref{eq:balance} in the open overlap gives
	\[
	Q'(u)=F_L(u)-F_R(u)<0.
	\]
	The potentials extend continuously to the fold values. Strict monotonicity and the intermediate value theorem prove the criterion, including necessity of the strict endpoint inequalities for an interior
	zero.
\end{proof}

\subsection{Construction, matching, and tails}
\begin{theorem}\label{thm:stationary}
	Under Assumptions~\ref{ass:kinetics} and \ref{ass:balance}, the stationary front has all the properties in Theorem~\ref{thm:main}(1). It is \(C^2\) on each open half-line. With
	\[
	\kappa_-^2=-F_L'(0),\qquad \kappa_+^2=-F_R'(\bar u),
	\]
	there are positive constants \(A_-,A_+\) such that
	\begin{equation}\label{eq:tails}
		\begin{aligned}
			u_s(x)&=A_-e^{\kappa_-x}(1+o(1)) &&(x\to-\infty),\\
			\bar u-u_s(x)&=A_+e^{-\kappa_+x}(1+o(1)) &&(x\to+\infty).
		\end{aligned}
	\end{equation}
	The corresponding derivative asymptotics follow by differentiating the first-integral equations. The potentials match necessarily at the jump of every increasing single-switch stationary front with
	\(u_s\in W^{2,\infty}(\R)\).
\end{theorem}
\begin{proof}
	Lemma~\ref{lem:branch-signs} gives the unique \(u_*\) and positivity of \(P_L\) on \((0,u_*]\) and \(P_R\) on \([u_*,\bar u)\). The first integrals for a front approaching the equilibria are
	\begin{equation}\label{eq:first-integrals}
		u_s'=\sqrt{2P_L(u_s)}\quad(x<0),\qquad
		u_s'=\sqrt{2P_R(u_s)}\quad(x>0).
	\end{equation}
	Define
	\begin{equation}\label{eq:time-maps}
		T_L(r)=-\int_r^{u_*}\frac{\dd s}{\sqrt{2P_L(s)}},\qquad
		T_R(r)=\int_{u_*}^r\frac{\dd s}{\sqrt{2P_R(s)}}.
	\end{equation}
	Both time maps have strictly positive derivative on their open domains.
	Taylor expansion at the equilibria gives
	\begin{equation}\label{eq:taylor}
		P_L(r)=\tfrac12\kappa_-^2r^2+O(r^3),\qquad
		P_R(r)=\tfrac12\kappa_+^2(\bar u-r)^2+O((\bar u-r)^3).
	\end{equation}
	In particular, the factor \(1/2\) is present; no sign assumption on \(F_j'\) throughout a whole branch is needed. The integrals in \eqref{eq:time-maps} diverge logarithmically at the endstates. Hence \(T_L\) maps \((0,u_*]\) onto \((-\infty,0]\), and \(T_R\) maps \([u_*,\bar u)\) onto \([0,\infty)\). Their inverses define \(u_s\) on the two half-lines.
	
	At the joining point the one-sided slopes agree because \(P_L(u_*)=P_R(u_*)>0\). Thus \(u_s\in C^1(\R)\).
	Its second derivative equals \(-F_L(u_s)\) on the left and \(-F_R(u_s)\) on the right and is bounded. Since the first derivative has no jump, this is also the distributional second derivative. Therefore \(u_s\in W^{2,\infty}(\R)\). Equation \eqref{eq:stationary-branches} defines a bounded increasing \(v_s\)
	with one jump and gives \(g(u_s,v_s)=0\) almost everywhere. For every
	\(\varphi\in C_c^\infty(\R)\),
	\[
	-\int_\R u_s'\varphi'\dd x+
	\int_\R f(u_s,v_s)\varphi\dd x=0.
	\]
	This proves the weak stationary equations. The value assigned to \(v_s(0)\) has no effect on them.
	
	The expansions \eqref{eq:taylor} in \eqref{eq:first-integrals} yield \eqref{eq:tails}, including finite positive amplitudes. They also imply exponential decay of \(u_s'\) and \(u_s''\), and hence \(u_s'\in H^1(\R)\). Notice that \(u_s\notin H^1(\R)\), since its right limit is nonzero; only its derivative has this integrability.
	
	For necessity, an increasing single-switch front satisfies the scalar ODE on each side. Its derivative tends to zero at the endstates: it is nonnegative and integrable, and its bounded derivative makes it
	uniformly continuous. Therefore the constants in both first integrals vanish. Matching the continuous first derivative at the switch forces \(P_L(r)=P_R(r)\) at the switching value \(r\). The uniqueness of the
	balance value and of the two time maps proves uniqueness up to translation.
\end{proof}

The interface conditions for this construction are
\( [u_s]_0=[u_s']_0=0\), where
\([z]_0=z(0+)-z(0-)\). The nondiffusing component has the jump
\begin{equation}\label{eq:jump-values}
	v^{\mathrm L}=h_L(u_*),\qquad
	v^{\mathrm R}=h_R(u_*),\qquad
	J_v=v^{\mathrm R}-v^{\mathrm L}>0.
\end{equation}
In \eqref{eq:jump-values} the symbols \(v^{\mathrm L},v^{\mathrm R}\) will be used below, to avoid confusing jump traces with the fold values \(v_-,v_+\) from (H2).

\paragraph{A fully verified cubic example}
\begin{example}\label{ex:cubic}
	Take
	\begin{equation}\label{eq:cubic}
		f(u,v)=v-2u,\qquad
		g(u,v)=u-\Gamma(v),\qquad
		\Gamma(v)=v^3-3v^2+\tfrac52v,
	\end{equation}
	and \(\K=[-1,2]\times[-1,3]\).
\end{example}
The inward inequalities can be checked without approximation:
\[
f(-1,v)=v+2\ge1,\quad f(2,v)=v-4\le-1,
\]
and, since \(\Gamma(-1)=-13/2\), \(\Gamma(3)=15/2\),
\[
g(u,-1)=u+13/2\ge11/2,\qquad
g(u,3)=u-15/2\le-11/2.
\]
Also \(f_u=-2\) and \(f_v=g_u=1\). The equilibria satisfy \(u=v/2\) and \(v(v-1)(v-2)=0\), so they are exactly
\[
(0,0),\qquad (u_C,v_C)=(1/2,1),\qquad
(\bar u,\bar v)=(1,2).
\]
At the outer equilibria the kinetic Jacobian is \(\left(\begin{smallmatrix}-2&1\\1&-5/2\end{smallmatrix}\right)\), with negative trace and determinant \(4\). At the middle equilibrium its lower-right entry is \(1/2\), and its determinant is \(-2\).
Thus (H3) holds. The fold coordinates are
\begin{equation}\label{eq:cubic-folds}
	v_\mp=1\mp\frac1{\sqrt6},\qquad
	u_\mp=\frac12\pm\frac1{3\sqrt6}.
\end{equation}
They satisfy all order and nondegeneracy requirements of (H2).
The outer branch ranges needed in (H2) lie inside the specified rectangle.

The identities
\[
\Gamma(2-v)=1-\Gamma(v),\qquad
f(1-u,2-v)=-f(u,v)
\]
give \(h_R(1-r)=2-h_L(r)\), and hence \(P_R(r)=P_L(1-r)\). Therefore \(Q(1/2)=0\).
Since \(u_+<1/2<u_-\), strict monotonicity of \(Q\) proves \(Q(u_+)>0>Q(u_-)\), verifying (H4) explicitly.
The switching values are
\begin{equation}\label{eq:cubic-jump}
	u_*=\frac12,\qquad
	v^{\mathrm L}=1-\frac1{\sqrt2},\qquad
	h_C(u_*)=1,\qquad
	v^{\mathrm R}=1+\frac1{\sqrt2}.
\end{equation}
Changing variables \(u=\Gamma(v)\) in \(P_L\) gives, exactly,
\[
P_L(1/2)=\int_0^{1-1/\sqrt2}(2\Gamma(v)-v)\Gamma'(v)\dd v
=\frac3{16}=P_R(1/2),\qquad u_s'(0)=\sqrt{\frac38}.
\]
For this example the reduced derivative along either part of the front is at most \(-1\), since \(\Gamma'\ge1\) on the used outer-branch segments and \(F_j'=-2+1/\Gamma'\). This additional pointwise inequality is not required by the general proof below.

\subsection{Coercivity and nonlinear local stability}\label{sec:stability}
The jump is now fixed at \(x=0\). All coefficients in this section are evaluated along this normalized stationary front. Define
\begin{equation}\label{eq:linear-coefficients}
	a^s_{11}=f_u(u_s,v_s),\ a^s_{12}=f_v(u_s,v_s),\
	a^s_{21}=g_u(u_s,v_s),\ a^s_{22}=-g_v(u_s,v_s),\ \chi=\frac{a_{12}^s}{a^s_{21}}. \notag
\end{equation}
The two closed front segments stay away from the folds. Consequently \(a^s_{12}, a^s_{21}, a^s_{22}, \chi\) are bounded above and below by positive constants, although they may have jumps at zero. Put
\begin{equation}\label{eq:scalar-operator}
	\mu=a^s_{11}+\frac{a^s_{12}a^s_{21}}{a^s_{22}},\qquad
	\Lop=-\partial_x^2-\mu(x),\qquad
	\Phi[p]=\int_\R (|p'|^2-\mu p^2)\dd x.
\end{equation}
This is the same coefficient as \(F_L'(u_s)\) on the left and \(F_R'(u_s)\) on the right. Its limits are
\(\mu(-\infty)=-\kappa_-^2<0\) and \(\mu(+\infty)=-\kappa_+^2<0\).

\paragraph{The interface contribution to the quadratic form}
\begin{lemma}\label{lem:coercivity}
	There exists a positive constant \(c_0\) such that
	\begin{equation}\label{eq:coercivity}
		\Phi[p]\ge c_0\|p\|_{H^1(\R)}^2,
		\qquad p\in H^1(\R).
	\end{equation}
	In particular, \(\Lop:H^1\to H^{-1}\) is invertible and its inverse preserves nonnegativity.
\end{lemma}
\begin{proof}
	Let \(w=u_s'>0\). Since \(u_s\in C^1(\R)\), the function \(w\) 	is continuous at \(x=0\). Differentiating the scalar stationary equations on the two half-lines gives
	\[
	w''+\mu w=0,\qquad x\ne0,
	\]
	where \(\mu=F_L'(u_s)\) on the left half-line and \(\mu=F_R'(u_s)\) on the right half-line. Since \(u_s(0)=u_*\), the stationary equations also give
	\[
	w'(0-)=-F_L(u_*),\qquad w'(0+)=-F_R(u_*).
	\]
	Thus, with \([w']_0=w'(0+)-w'(0-)\),
	\[
	[w']_0=-J_f,\qquad J_f=F_R(u_*)-F_L(u_*)>0.
	\]
	
	Let \(\delta_0\) denote the Dirac delta distribution at \(x=0\), equivalently the unit point mass at the origin. It is defined by 
	\[
	\langle\delta_0,\varphi\rangle=\varphi(0),
	\qquad \varphi\in C_c^\infty(\R).
	\]
	The trace map at \(0\) is continuous on \(H^1(\R)\), so \(\delta_0\in H^{-1}(\R)\). By continuity of \(w\), its weak first derivative agrees with its classical derivative on the two half-lines. Integrating by parts on each half-line gives
	\[
	\begin{aligned}
		\langle D^2w,\varphi\rangle
		&=-\int_\R w'\varphi'\,\dd x\\
		&=\int_{\R\setminus\{0\}}w''\varphi\,\dd x
		+\bigl(w'(0+)-w'(0-)\bigr)\varphi(0).
	\end{aligned}
	\]
	Since \(\Lop=-\partial^2_x-\mu\) and \(w''+\mu w=0\) away from the origin, it follows that
	\begin{equation}\label{eq:delta-identity}
		\Lop w=-[w']_0\delta_0=J_f\delta_0.
	\end{equation}
	
	For \(p\in C_c^\infty(\R)\), set \(\psi=p/w\). The positivity and continuity of \(w\) ensure that \(\psi\) is continuous at zero, with \(\psi(0)=p(0)/w(0)\). On each open half-line, expanding
	\(p'=w'\psi+w\psi'\) gives
	\[
	|p'|^2-\mu|p|^2
	=w^2|\psi'|^2
	+ww'(|\psi|^2)'
	+\bigl((w')^2-\mu w^2\bigr)|\psi|^2.
	\]
	Using \(w''=-\mu w\), one has
	\[
	(ww')'=(w')^2+ww''=(w')^2-\mu w^2.
	\]
	Consequently,
	\[
	|p'|^2-\mu|p|^2
	=w^2|\psi'|^2+\bigl(ww'|\psi|^2\bigr)',
	\qquad x\ne0.
	\]
	
	The function \(\psi\) has compact support. Integrating the last identity on the two half-lines therefore leaves only the boundary contributions at the origin:
	\[
	\begin{aligned}
		\int_{-\infty}^{0}\bigl(ww'|\psi|^2\bigr)'\,\dd x
		&+\int_0^\infty\bigl(ww'|\psi|^2\bigr)'\,\dd x\\
		&=w(0)\bigl(w'(0-)-w'(0+)\bigr)|\psi(0)|^2\\
		&=-w(0)[w']_0|\psi(0)|^2
		=\frac{J_f}{w(0)}|p(0)|^2.
	\end{aligned}
	\]
	Substituting this contribution into the integral defining
	\(\Phi[p]\) yields
	\begin{equation}\label{eq:ground-state}
		\Phi[p]
		=\int_\R w^2\left|\left(\frac{p}{w}\right)'\right|^2\,\dd x
		+\frac{J_f}{w(0)}|p(0)|^2.
	\end{equation}
	The coefficient and the sign of the trace term follow from 	\([w']_0=-J_f\). Density gives \(\Phi\ge0\) on \(H^1\). It also shows that \(\Phi[p]=0\) forces \(p=0\): approximation in 	\(H^1\) and restriction to each compact interval show that \((p/w)'=0\) there and that \(p(0)=0\).
	
	For completeness, nonnegativity improves to a uniform gap. Choose \(m>0\) and \(R>0\) such that \(\mu\le-m\) outside \([-R,R]\). If the gap in \(L^2\) failed, there would be \(p_n\in H^1\) with
	\(\|p_n\|_2=1\) and \(\Phi[p_n]\to0\). 	Since \(\mu\) is bounded, this sequence is bounded in \(H^1\).
	After passing to a subsequence, \(p_n\rightharpoonup p\) in \(H^1\) and \(p_n\to p\) in \(L^2([-R,R])\).
	Writing the form as
	\[
	\Phi[z]=\|z'\|_2^2+\int\mu_-z^2\dd x-\int\mu_+z^2\dd x,
	\qquad \mu_\pm=\max\{\pm\mu,0\},
	\]
	the positive part \(\mu_+\) has compact support. Weak lower semicontinuity therefore gives \(\Phi[p]\le0\), so \(p=0\). On the other hand,
	\[
	\Phi[p_n]\ge\|p_n'\|_2^2+
	m\int_{|x|>R}p_n^2\dd x-
	\|\mu\|_\infty\int_{-R}^R p_n^2\dd x
	\]
	contradicts \(\|p_n\|_2=1\) and local convergence to zero. 	Thus \(\Phi[p]\ge c\|p\|_2^2\).
	Finally \(\|p'\|_2^2\le\Phi[p]+\|\mu\|_\infty\|p\|_2^2\) gives \eqref{eq:coercivity}.
	
	Invertibility follows from the coercive bounded bilinear form. 	If \(\Lop z\ge0\) in \(H^{-1}\), testing with \(z^-:=\max\{-z,0\}\) gives \(0\le\langle\Lop z,z^-\rangle=-\Phi[z^-]\). Coercivity implies \(z^-=0\). No quotient condition at infinity is needed; see also Appendix~\ref{app:comparison}.
\end{proof}

\paragraph{A weighted estimate for the coupled system}
For \(p\in H^1(\R)\) and \(q\in L^2(\R)\), define
\begin{align}\label{eq:energy-dissipation}
	\Energy[p,q]&=\frac12\int_\R(p^2+\chi q^2)\dd x,\notag\\
	\Diss[p,q]&=\int_\R\bigl(|p'|^2-a^s_{11} p^2-2a^s_{12} p q+a^s_{22} \chi q^2\bigr)\dd x.
\end{align}
This is a perturbation energy, with no spatial cutoff and no claim of a nonlinear global free-energy structure.

\begin{lemma}\label{lem:coupled-energy}
	There exists a positive constant \(c_1\) such that
	\begin{equation}\label{eq:dissipation-gap}
		\Diss[p,q]\ge c_1\bigl(\|p\|_{H^1}^2+\|q\|_2^2\bigr).
	\end{equation}
	Moreover, solutions of the linearized system
	\begin{equation}\label{eq:linearized}
		p_t=p_{xx}+a^s_{11}p+a^s_{12}q,\qquad q_t=a^s_{21}p-a^s_{22}q
	\end{equation}
	satisfy \(\frac{\mathrm d}{\mathrm dt}\Energy=-\Diss\), in the energy sense, and decay exponentially in \(L^2(\R)^2\).
\end{lemma}
\begin{proof}
	The choice \(\chi=a_{12}^s/a^s_{21}\) makes the coupling terms symmetric. Completing the square gives
	\begin{equation}\label{eq:complete-square}
		\Diss[p,q]=\Phi[p]+\int_\R a^s_{22}\chi\left(q-\frac{a^s_{21}}{a^s_{22}} p\right)^2\dd x.
	\end{equation}
	Lemma~\ref{lem:coercivity}, positivity of \(a^s_{22}\chi\), and boundedness of \(a^s_{21}/a^s_{22}\) give \eqref{eq:dissipation-gap}. Multiplication of the first equation by \(p\), and of the second by \(\chi q\), proves the energy identity. No derivative of \(\chi\) occurs, 	because the second component has no spatial diffusion. The calculation is valid first for regular data and then by density 	and integration in time for \(L^2\) data. Since \(\chi\) is bounded above 	and below, \(\Energy\) is equivalent to the squared \(L^2\) norm. The energy identity and \eqref{eq:dissipation-gap} imply exponential decay.
\end{proof}

\subsection{Nonlinear exponential stability}
\begin{theorem}\label{thm:nonlinear}
	The conclusion of Theorem~\ref{thm:main}(2) holds.
\end{theorem}
\begin{proof}
	Set \(p=u-u_s\), \(q=v-v_s\). Taylor expansion on \(\K\) gives 	\begin{equation}\label{eq:nonlinear-perturbation}
		p_t=p_{xx}+a^s_{11}p+a^s_{12}q+N_1(p,q),\qquad
		q_t=a^s_{21}p-a^s_{22}q+N_2(p,q),
	\end{equation}
	where, for a uniform constant \(C\),
	\begin{equation}\label{eq:remainder}
		|N_1|+|N_2|\le C(|p|+|q|)^2.
	\end{equation}
	All estimates are made in fixed spatial coordinates, so no uncontrolled transport term is introduced.
	
	Choose \(\varepsilon_*>0\) small. As long as \(\|p(t)\|_\infty+\|q(t)\|_\infty\le\varepsilon_*\),
	Lemmas~\ref{lem:coupled-energy} and \eqref{eq:remainder} give
	\[
	\frac{\mathrm d}{\mathrm dt}\Energy
	\le-\Diss+C\varepsilon_*(\|p\|_2^2+\|q\|_2^2)
	\le-\tfrac12\Diss\le-2\gamma\Energy
	\]
	for some \(\gamma>0\). Thus
	\begin{equation}\label{eq:nonlinear-L2}
		\|p(t)\|_2+\|q(t)\|_2
		\le C e^{-\gamma t}(\|p_0\|_2+\|q_0\|_2).
	\end{equation}
	These energy inequalities hold for mild solutions by the usual time-integrated approximation in \(L^2\); bounded multiplication coefficients and \eqref{eq:remainder} justify passage to the limit.
	
	It remains to control the supremum norms, including that of the nondiffusing component. On \([0,1]\), the local Lipschitz estimate gives 
	\begin{equation}\label{eq:short-sup}
		\|p(t)\|_\infty+\|q(t)\|_\infty
		\le C\bigl(\|p_0\|_\infty+\|q_0\|_\infty\bigr).
	\end{equation}
	For \(t\ge1\), use the first perturbation equation on \([t-1,t]\) and \(\|S(s)z\|_\infty\le C s^{-1/4}\|z\|_2\) in one dimension. 
	The exact nonlinear reaction difference is bounded in \(L^2\) by
	\(C(\|p\|_2+\|q\|_2)\), so
	\begin{align}\label{eq:p-smoothing}
		\|p(t)\|_\infty
		&\le C\|p(t-1)\|_2+
		C\int_{t-1}^t(t-s)^{-1/4}(\|p(s)\|_2+\|q(s)\|_2)\dd s\notag\\
		&\le C e^{-\gamma(t-1)}\N(p_0,q_0).
	\end{align}
	The time singularity is integrable.
	
	The two front segments are a positive distance from the folds. By continuity of \(g_v\), shrinking \(\varepsilon_*\) if necessary makes the exact mean-value equation for \(q\) take the form
	\[
	q_t=\widetilde c(x,t)p+\widetilde d(x,t)q,\qquad
	|\widetilde c|\le C,\quad \widetilde d\le-k_*/2<0,
	\]
	where \(k_*:=\essinf a^s_{22}>0\). The pointwise variation-of-constants formula therefore gives
	\begin{equation}\label{eq:q-sup}
		\|q(t)\|_\infty\le e^{-k_*t/2}\|q_0\|_\infty+
		C\int_0^t e^{-k_*(t-s)/2}\|p(s)\|_\infty\dd s.
	\end{equation}
	Combining \eqref{eq:short-sup}--\eqref{eq:q-sup}, with any
	\(0<\omega<\min\{\gamma,k_*/2\}\), proves
	\[
	\|p(t)\|_\infty+\|q(t)\|_\infty
	\le C e^{-\omega t}\N(p_0,q_0)
	\]
	as long as the smallness condition holds.
	
	The constants are independent of the continuation time. Choose 	\(\delta\) so that \(C\delta<\varepsilon_*/2\). Continuity in the supremum norm and the strict improvement to 	\(\varepsilon_*/2\) preclude a first exit from the neighborhood. The estimates consequently hold for all \(t\ge0\), proving 	\eqref{eq:main-stability}. Choosing the neighborhood inside the two stable-branch tubes proves branch preservation as well.
\end{proof}

\begin{remark}[Translation and topology]\label{rem:topology}
	The same theorem applies about every fixed translate of \((u_s,v_s)\).
	This does not produce a time-dependent phase or orbital stability in a 	weaker norm. Indeed, for \(h\to0\), \(h\ne0\), 
	\[
	\liminf\|v_s(\cdot-h)-v_s\|_\infty\ge J_v,
	\qquad
	\|v_s(\cdot-h)-v_s\|_2=O(|h|^{1/2}).
	\]
	The first fact follows on the interval between the two jump locations; 	the second follows by splitting off the jump and using the square integrability of the regular branch derivatives. Thus small translated
	fronts are excluded by the supremum component of \(\N\). The absence of a translation eigenvector in this perturbation space is also 	consistent with the distributional derivative of \(v_s\) containing 	\(J_v\delta_0\).
\end{remark}

\subsection{Smooth transition layers and level positions}\label{sec:layers}
\paragraph{Finite-time estimates for regularized data}
The family \eqref{eq:mollified-data} removes the corner and derivative ambiguity of a piecewise exponential interpolation. Since \(v_s\) is increasing from zero to \(\bar v\), it is a bounded function of total variation \(\bar v\), and the convolution stays in \([0,\bar v]\). Thus Proposition~\ref{prop:wp} applies to all these data.

\begin{lemma}\label{lem:mollification}
	There is \(C\), independent of \(\lambda\ge1\), such that
	\begin{equation}\label{eq:mollification-estimates}
		\|v_0^\lambda-v_s\|_1\le\frac{\bar v}{\sqrt\pi\lambda},\qquad
		\|v_0^\lambda-v_s\|_2\le C\lambda^{-1/2},\qquad
		(v_0^\lambda)'(x)\ge J_v\lambda\eta(\lambda x)>0.
	\end{equation}
\end{lemma}
\begin{proof}
	Denote by \(\TV(v_s)\) the total variation of the profile \(v_s\). If \(\nu=Dv_s\) is its distributional derivative, then
	\[
	\TV(v_s)=|\nu|(\R),
	\]
	where \(|\nu|\) is the total variation measure of \(\nu\). For the right-continuous representative of \(v_s\), this is equivalently
	\[
	\TV(v_s)=
	\sup_{\substack{N\ge1\\x_0<\cdots<x_N}}
	\sum_{j=1}^N |v_s(x_j)-v_s(x_{j-1})|,
	\qquad x_j\in\R.
	\]
	Since \(v_s\) is nondecreasing, \(\mu\) is a positive measure and the sum telescopes to \(v_s(x_N)-v_s(x_0)\). Using the limits of \(v_s\) at spatial infinity gives
	\[
	\TV(v_s)=\nu(\R)
	=v_s(+\infty)-v_s(-\infty)=\bar v,
	\]
	where \(\bar v\) is the second component of the right endstate \((\bar u,\bar v)\).
	
	For \(h>0\), the right-continuous representative satisfies
	\[
	v_s(x)-v_s(x-h)=\nu((x-h,x]).
	\]
	By Tonelli's theorem,
	\[
	\begin{aligned}
		\|v_s(\cdot-h)-v_s\|_1
		&=\int_\R\int_\R
		\mathbf 1_{\{x-h<y\le x\}}\,\dd\nu(y)\,\dd x\\
		&=\int_\R
		\left(\int_y^{y+h}\dd x\right)\dd\nu(y)
		=h\,\TV(v_s).
	\end{aligned}
	\]
	A change of variable gives the same identity with \(|h|\) for \(h<0\). The identity also holds for \(h=0\).
	
	The Gaussian kernel \(\eta_\lambda(h)=\lambda\eta(\lambda h)\), with \(\eta(y)=\pi^{-1/2}e^{-y^2}\), has unit mass. Hence
	\[
	v_0^\lambda(x)-v_s(x)
	=\int_\R \eta_\lambda(h)
	\bigl(v_s(x-h)-v_s(x)\bigr)\,\dd h.
	\]
	Taking the absolute value, integrating in \(x\), and applying Tonelli's theorem yields
	\[
	\begin{aligned}
		\|v_0^\lambda-v_s\|_1
		&\le
		\int_\R\eta_\lambda(h)
		\|v_s(\cdot-h)-v_s\|_1\,\dd h\\
		&=\frac{\bar v}{\lambda}
		\int_\R |y|\eta(y)\,\dd y
		=\frac{\bar v}{\sqrt{\pi}\lambda}.
	\end{aligned}
	\]
	The last equality uses
	\[
	\int_\R |y|\eta(y)\,\dd y
	=\frac{2}{\sqrt{\pi}}\int_0^\infty y e^{-y^2}\,\dd y
	=\frac{1}{\sqrt{\pi}}.
	\]
	
	Since \(0\le v_s\le\bar v\) and \(\eta_\lambda\) is a nonnegative kernel of unit mass, one also has
	\(0\le v_0^\lambda\le\bar v\). Thus
	\[
	\|v_0^\lambda-v_s\|_2^2
	\le \|v_0^\lambda-v_s\|_\infty
	\|v_0^\lambda-v_s\|_1
	\le \frac{\bar v^2}{\sqrt{\pi}\lambda}.
	\]
	In particular, the second estimate holds with \(C=\bar v/\pi^{1/4}\).
	
	The jump at \(x=0\) contributes an atom of mass 
	\[
	\nu(\{0\})=v_s(0+)-v_s(0-)=J_v.
	\]
	Since \(\nu\) is positive, \(\nu\ge J_v\delta_0\). Differentiating the Gaussian convolution and integrating by parts against \(Dv_s\) gives, for every \(x\in\R\),
	\[
	\begin{aligned}
		(v_0^\lambda)'(x)
		&=\int_\R \eta_\lambda'(x-y)v_s(y)\,\dd y\\
		&=\int_\R \eta_\lambda(x-y)\,\dd\nu(y)
		\ge J_v\eta_\lambda(x)
		=J_v\lambda\eta(\lambda x)>0.
	\end{aligned}
	\]
	The integration by parts follows by inserting a spatial cutoff and passing to the limit using the boundedness of \(v_s\) and the Gaussian decay.
\end{proof}

\begin{proposition}\label{prop:finite-time}
	For each \(T<\infty\), the solution from \eqref{eq:mollified-data} satisfies \eqref{eq:main-finite}. In addition, 
	\begin{equation}\label{eq:finite-L1}
		\sup_{0\le t\le T}
		\bigl(\|u^\lambda(t)-u_s\|_1+\|v^\lambda(t)-v_s\|_1\bigr)
		\le C_T\lambda^{-1}.
	\end{equation}
\end{proposition}
\begin{proof}
	Apply \eqref{eq:Lp-dependence} with the stationary solution, first for 	\(p=1\) and then for \(p=2\), using
	Lemma~\ref{lem:mollification} and \(u_0^\lambda-u_s=0\). 
	This proves \eqref{eq:finite-L1} and the \(v\)-estimate in 	\eqref{eq:main-finite}. For \(p=u^\lambda-u_s\), the heat formula has zero initial value. Since
	\(\|S(s)z\|_\infty\le(4\pi s)^{-1/2}\|z\|_1\),
	\[
	\|p(t)\|_\infty\le
	C\int_0^t(t-s)^{-1/2}
	\bigl(\|u^\lambda(s)-u_s\|_1+
	\|v^\lambda(s)-v_s\|_1\bigr)\dd s
	\le C_T\lambda^{-1}.
	\]
	The constants arise from finite-time Lipschitz estimates and are not claimed to be bounded as \(T\to\infty\).
\end{proof}

\begin{proposition}\label{prop:level}
	Fix \(\theta\in(v^{\mathrm L},v^{\mathrm R})\). For the solution in Proposition~\ref{prop:finite-time}, the level \(X_\theta^\lambda(t)\) exists uniquely for every finite \(t\), belongs to \(C^1\) in time, and satisfies
	\begin{equation}\label{eq:level-identity}
		\dot X_\theta^\lambda(t)=
		-\frac{g(u^\lambda(X_\theta^\lambda(t),t),\theta)}
		{v_x^\lambda(X_\theta^\lambda(t),t)}.
	\end{equation}
	For each fixed \(T\), the bound \eqref{eq:main-level} holds for \(\lambda\ge\lambda_T\). If \(\theta>h_C(u_*)\), this level has negative velocity on \([0,T]\) for all sufficiently large \(\lambda\).
	If \(\theta<h_C(u_*)\), its velocity is positive under the same finite-time qualification.
\end{proposition}
\begin{proof}
	Fix \(\lambda\ge1\) and write \(W^\lambda=(u^\lambda,v^\lambda)\). The stationary profile satisfies \(u_s\in C^1(\R)\cap W^{2,\infty}(\R)\), so \(u_s'\in\BUC(\R)\). The Gaussian regularization \(v_0^\lambda\) is smooth with bounded derivatives.
	Set
	\[
	D=\sup_{\K}|g_v|,
	\qquad L_g=\sup_{\K}|g_u|.
	\]
	
	The differentiation argument in Lemma~\ref{lem:uniform-gradient} gives
	\[
	p(t):=u_x^\lambda(t)
	=S(t)u_s'
	+\int_0^t
	(\partial_xG_{t-s})*
	f(u^\lambda(s),v^\lambda(s))\,\dd s.
	\]
	For each \(T>0\), this formula defines 	\(p\in C([0,T];\BUC(\R))\). Indeed, away from \(s=t\) the
	derivative kernels vary continuously in \(L^1\), and convolution with each such kernel maps \(L^\infty\) into \(\BUC\). The contribution from \(t-\varepsilon<s<t\) is bounded in supremum norm by
	\[
	\sup_{\K}|f|\int_0^\varepsilon\|\partial_xG_r\|_1\,\dd r
	\le C\sqrt{\varepsilon}.
	\]
	This gives continuity of the derivative integral by truncation.
	At \(t=0\), the integral is \(O(\sqrt t)\) and 	\(S(t)u_s'\to u_s'\) in \(\BUC\).
	
	For the ODE component, use the representative obtained by solving
	\[
	\partial_t v^\lambda(x,t)
	=g(u^\lambda(x,t),v^\lambda(x,t)),
	\qquad v^\lambda(x,0)=v_0^\lambda(x),
	\]
	at each \(x\). The inward conditions preserve the \(v\)-interval of \(\K\), and uniqueness identifies this representative with the mild component. Subtracting the ODEs at \(x\) and \(x+h\) and applying Gronwall's inequality gives continuous dependence on \(x\), uniformly on compact time intervals. In particular,
	\(v^\lambda\) and \(v_t^\lambda=g(u^\lambda,v^\lambda)\) are jointly continuous.
	
	The spatial difference quotient of \(v^\lambda\) satisfies a scalar linear ODE. Its coefficients are the averages of \(g_u\) and \(g_v\) along the segment joining \(W^\lambda(x,t)\) and \(W^\lambda(x+h,t)\). As \(h\to0\), these coefficients converge locally uniformly to \(g_u(W^\lambda(x,t))\) and \(g_v(W^\lambda(x,t))\), while the difference quotient of \(u^\lambda\) converges locally uniformly to \(p\). Passing to the limit in the variation-of-constants formula gives a jointly continuous derivative \(q=v_x^\lambda\) satisfying
	\[
	q_t=g_u(W^\lambda)p+g_v(W^\lambda)q,
	\qquad
	q(x,0)=(v_0^\lambda)'(x).
	\]
	
	Both initial profiles are nondecreasing. For \(v_0^\lambda\), this follows from Lemma~\ref{lem:mollification}. Proposition~\ref{prop:wp} therefore gives \(p\ge0\).
	For fixed \(x\), let
	\[
	E_x(t,s)=
	\exp\left(\int_s^t g_v(W^\lambda(x,\tau))\,\dd \tau\right).
	\]
	Then
	\[
	q(x,t)=E_x(t,0)(v_0^\lambda)'(x)
	+\int_0^t E_x(t,s)g_u(W^\lambda(x,s))p(x,s)\,\dd s.
	\]
	The integral is nonnegative by (H1), and \(E_x(t,0)\ge e^{-Dt}\). Lemma~\ref{lem:mollification} now gives
	\begin{equation}\label{eq:slope-lower-finite}
		v_x^\lambda(x,t)
		\ge e^{-Dt}(v_0^\lambda)'(x)
		\ge J_v\lambda e^{-Dt}\eta(\lambda x)>0.
	\end{equation}
	
	Boundedness and spatial monotonicity give the limits 
	\[
	W_\pm^\lambda(t)=\lim_{x\to\pm\infty}W^\lambda(x,t).
	\]
	The convolution defining \(v_0^\lambda\) preserves the end limits of \(v_s\) by dominated convergence. Thus
	\(W_-^\lambda(0)=(0,0)\) and \(W_+^\lambda(0)=(\bar u,\bar v)\).
	For a bounded function with an end limit, convolution with the heat kernel preserves that limit. Applying this observation to the initial term in \eqref{eq:mild} and using dominated convergence in the reaction integrals yields
	\[
	W_\pm^\lambda(t)
	=W_\pm^\lambda(0)
	+\int_0^t
	\bigl(f(W_\pm^\lambda(s)),g(W_\pm^\lambda(s))\bigr)\,\dd s.
	\]
	The two initial endstates are equilibria of this ODE system.
	Uniqueness therefore gives
	\[
	W_-^\lambda(t)=(0,0),
	\qquad W_+^\lambda(t)=(\bar u,\bar v),
	\qquad t\ge0.
	\]
	
	Since \(0<\theta<\bar v\), the strict monotonicity and end limits of \(v^\lambda(\cdot,t)\) give a unique point \(X_\theta^\lambda(t)\) satisfying \(v^\lambda(X_\theta^\lambda(t),t)=\theta\).
	The implicit function theorem applies at each \(t>0\) by \eqref{eq:slope-lower-finite}. Differentiating the level identity gives
	\[
	v_x^\lambda(X_\theta^\lambda(t),t)\dot X_\theta^\lambda(t)
	+g(u^\lambda(X_\theta^\lambda(t),t),\theta)=0,
	\]
	which is \eqref{eq:level-identity}.
	At \(t=0\), write \(X_0=X_\theta^\lambda(0)\). For each \(\varepsilon>0\), the strict inequalities at
	\(X_0-\varepsilon\) and \(X_0+\varepsilon\) persist for small positive times. Hence \(X_\theta^\lambda(t)\to X_0\) as \(t\downarrow0\). The mean value theorem gives
	\[
	\frac{X_\theta^\lambda(t)-X_0}{t}
	=-\frac{[v^\lambda(X_0,t)-v^\lambda(X_0,0)]/t}
	{v_x^\lambda(\xi_t,t)},
	\]
	where \(\xi_t\) lies between \(X_0\) and \(X_\theta^\lambda(t)\).
	Joint continuity of \(v_x^\lambda\) and \(v_t^\lambda\) gives \eqref{eq:level-identity} at \(t=0\) with a right derivative. The same formula gives continuity of the derivative up to \(t=0\).
	
	Choose \(L_s\) so that \(\|u_s'\|_\infty\le L_s\) and \(v_s\) is \(L_s\)-Lipschitz on each half-line. Write
	\[
	v_s(x)=b(x)+J_v\mathbf 1_{(0,\infty)}(x)
	\qquad (x\ne0),
	\qquad b(0)=v^{\mathrm L}.
	\]
	Removing the jump makes \(b\) continuous at zero. Its Lipschitz bounds on the two half-lines then give the same bound on \(\R\), by splitting any interval crossing zero at \(x=0\).
	
	For \(R\ge1\), put
	\[
	x_\pm=\pm R/\lambda,
	\qquad v_-^*=v^{\mathrm L},
	\qquad v_+^*=v^{\mathrm R},
	\qquad \tau_R=\int_R^\infty\eta(y)\,\dd y.
	\]
	The Lipschitz bound for \(b\) gives
	\[
	\begin{aligned}
		|(\eta_\lambda*b)(x_\pm)-v^{\mathrm L}|
		&\le \int_\R\eta(y)
		|b(x_\pm-y/\lambda)-b(0)|\,\dd y\\
		&\le \frac{L_s}{\lambda}
		\left(R+\frac{1}{\sqrt{\pi}}\right).
	\end{aligned}
	\]
	Moreover,
	\[
	(\eta_\lambda*\mathbf 1_{(0,\infty)})(x)
	=\int_{-\infty}^{\lambda x}\eta(y)\,\dd y.
	\]
	Since \(\eta\) is even, this convolution equals \(\tau_R\) at \(x_-\) and \(1-\tau_R\) at \(x_+\). Combining the continuous and jump contributions yields
	\begin{equation}\label{eq:level-endpoint-data}
		|v_0^\lambda(x_\pm)-v_\pm^*|
		\le J_v\tau_R+
		\frac{L_s}{\lambda}\left(R+\frac{1}{\sqrt{\pi}}\right).
	\end{equation}
	
	Fix \(T>0\), and denote by \(A_T\) a constant such that
	\[
	\sup_{0\le t\le T}\|u^\lambda(t)-u_s\|_\infty
	\le A_T\lambda^{-1}
	\]
	in Proposition~\ref{prop:finite-time}. Since \(u_s(0)=u_*\),
	\[
	|u^\lambda(x_\pm,t)-u_*|
	\le \frac{A_T+L_sR}{\lambda},
	\qquad 0\le t\le T.
	\]
	For \(z_\pm(t)=v^\lambda(x_\pm,t)-v_\pm^*\), the identity \(g(u_*,v_\pm^*)=0\) and the Lipschitz bounds for \(g\) give 
	\[
	|z_\pm(t)|
	\le |z_\pm(0)|
	+\int_0^t
	\left(D|z_\pm(s)|
	+\frac{L_g(A_T+L_sR)}{\lambda}\right)\dd s.
	\]
	Using \eqref{eq:level-endpoint-data} in Gronwall's inequality gives
	\[
	\sup_{0\le t\le T}|z_\pm(t)|
	\le e^{DT}\left[
	J_v\tau_R+
	\frac{
		L_s(R+\pi^{-1/2})+L_gT(A_T+L_sR)
	}{\lambda}
	\right].
	\]
	
	Let
	\[
	\delta_\theta
	=\min\{\theta-v^{\mathrm L},\,v^{\mathrm R}-\theta\}>0.
	\]
	Choose \(R_T\ge1\) so that \(e^{DT}J_v\tau_{R_T}<\delta_\theta/4\). With this choice fixed, take \(\lambda_T\ge1\) sufficiently large that the second term in the preceding bound is below
	\(\delta_\theta/4\) for every \(\lambda\ge\lambda_T\).
	It follows that, uniformly for \(0\le t\le T\),
	\[
	v^\lambda(-R_T/\lambda,t)<\theta
	<v^\lambda(R_T/\lambda,t).
	\]
	Strict monotonicity therefore gives
	\[
	|X_\theta^\lambda(t)|\le R_T/\lambda.
	\]
	Since \(\eta\) decreases with \(|x|\), the slope estimate \eqref{eq:slope-lower-finite} implies
	\[
	v_x^\lambda(X_\theta^\lambda(t),t)
	\ge J_v e^{-DT}\eta(R_T)\lambda
	=:c_T\lambda,
	\qquad c_T>0.
	\]
	The level identity now gives 
	\[
	|\dot X_\theta^\lambda(t)|
	\le \frac{\sup_{\K}|g|}{c_T\lambda}.
	\]
	Together with the position bound, this proves \eqref{eq:main-level}.
	
	At the level position one also has
	\[
	|u^\lambda(X_\theta^\lambda(t),t)-u_*|
	\le \frac{A_T+L_sR_T}{\lambda},
	\qquad 0\le t\le T.
	\]
	The outer roots \(v^{\mathrm L}\) and \(v^{\mathrm R}\) are simple with \(g_v<0\), and \(h_C(u_*)\) is the only root between them. Hence
	\[
	g(u_*,\theta)
	\begin{cases}
		<0,& v^{\mathrm L}<\theta<h_C(u_*),\\
		>0,& h_C(u_*)<\theta<v^{\mathrm R}.
	\end{cases}
	\]
	For \(\theta\ne h_C(u_*)\), increasing \(\lambda_T\) if necessary gives
	\[
	\bigl|g(u^\lambda(X_\theta^\lambda(t),t),\theta)
	-g(u_*,\theta)\bigr|
	\le \frac{L_g(A_T+L_sR_T)}{\lambda}
	<\frac12|g(u_*,\theta)|
	\]
	uniformly on \([0,T]\). The numerator in \eqref{eq:level-identity} thus has the sign of 	\(g(u_*,\theta)\). Since the denominator is positive, \(\dot X_\theta^\lambda<0\) when \(\theta>h_C(u_*)\)
	and \(\dot X_\theta^\lambda>0\) when \(\theta<h_C(u_*)\).
\end{proof}

Propositions~\ref{prop:finite-time} and \ref{prop:level} complete Theorem~\ref{thm:main}(3); Theorems~\ref{thm:stationary} and \ref{thm:nonlinear} prove its other two parts. The level-set velocity
in \eqref{eq:level-identity} does not depend on a moving-coordinate decomposition. Different levels of a deforming transition layer may have different instantaneous velocities. Selecting a level does not select the propagation direction of an entire wave.

\paragraph{What would imply logarithmic drift?}
The finite-time slope bound above deteriorates with \(T\).
It does not provide a global lower or upper bound proportional to
\(\lambda+t\). The following implication records the precise additional
control required by a level-set argument.

\begin{proposition}[Conditional logarithmic drift]\label{prop:conditional}
	Suppose a sufficiently regular solution has a unique level
	\(v(X(t),t)=\theta\), with \(v_x(X(t),t)>0\), for every \(t\ge0\).
	Assume that there are \(\lambda>0\) and constants
	\(g_0,g_1,s_0,s_1>0\), independent of time, such that
	\begin{equation}\label{eq:global-slope-hypotheses}
		g_0\le g(u(X(t),t),\theta)\le g_1,\qquad
		s_0(\lambda+t)\le v_x(X(t),t)\le s_1(\lambda+t)
		\quad(t\ge0).
	\end{equation}
	Then
	\begin{align}\label{eq:conditional-speed}
		\frac{g_0/s_1}{\lambda+t}&\le-\dot X(t)\le
		\frac{g_1/s_0}{\lambda+t},\notag\\
		\frac{g_0}{s_1}\log\!\left(1+\frac t\lambda\right)
		&\le X(0)-X(t)\le
		\frac{g_1}{s_0}\log\!\left(1+\frac t\lambda\right).
	\end{align}
	In particular \(X(t)\to-\infty\). This conclusion does not imply
	monotonicity of \(|\dot X|\). Replacing \(g\) by \(-g\) in the
	assumptions gives the corresponding rightward statement.
\end{proposition}
\begin{proof}
	The implicit differentiation identity \(\dot X=-g(u(X,t),\theta)/v_x(X,t)\) and
	\eqref{eq:global-slope-hypotheses} give the first line of \eqref{eq:conditional-speed}. Integrating from zero to \(t\) gives the second line. All constants are fixed before taking \(t\to\infty\).
\end{proof}

The estimates \eqref{eq:global-slope-hypotheses} are additional hypotheses, not consequences of (H1)--(H4) proved in this paper. The proposition is an elementary conditional implication, not an existence theorem for creeping fronts. Section~\ref{sec:pinning} will show that its all-time assumptions fail for the two regularization families considered here. Neither the transition through the middle branch nor the required global slope growth is established by the finite-time argument. In particular, no travel-time estimate
independent of the traveled distance can replace these hypotheses.

\section{Stationary pinning of narrow-layer regularizations}\label{sec:pinning}
This section proves Theorem~\ref{thm:pinning-summary} by applying the comparison argument of Section~\ref{sec:order} to fixed translates of the stationary front constructed in Theorem~\ref{thm:main}. For both the exponential bridge and the Gaussian regularization, two such translates bound the initial profile, and comparison preserves these bounds for all time. Each level in the stationary jump interval therefore stays within a fixed neighborhood of the jump, ruling out
unbounded logarithmic displacement for both families.
\subsection{Tail control for the stationary front}
Let \(W_s=(u_s,v_s)\) be the stationary front normalized at zero. Its one-sided traces are \(v^{\mathrm L}\) and \(v^{\mathrm R}\), and \(J_v=v^{\mathrm R}-v^{\mathrm L}>0\). Set \(q(x)=v_s'(x)>0\) on the two open half-lines.

\begin{lemma}\label{lem:stationary-q}
	There are \(\Upsilon,c,C_0>0\) such that
	\begin{equation}\label{eq:q-tail-lower}
		q(x)\ge c e^{\Upsilon x}\quad(x<0),\qquad
		q(x)\ge c e^{-\Upsilon x}\quad(x>0),
	\end{equation}
	and
	\begin{equation}\label{eq:q-comparability}
		C_0^{-1}e^{-\Upsilon|x-y|}q(x)\le q(y)
		\le C_0e^{\Upsilon|x-y|}q(x)\qquad(x,y\ne0).
	\end{equation}
\end{lemma}
\begin{proof}
	On either used branch segment, 	\(q=h_j'(u_s)u_s'\), with \(h_j'\) bounded above and below by
	positive constants. Its logarithmic derivative is
	\[
	\frac{q'}q=\frac{h_j''(u_s)}{h_j'(u_s)}u_s'
	+\frac{u_s''}{u_s'}.
	\]
	The first term is bounded. The second is bounded on compact portions of either half-line and tends to \(\kappa_-\) or \(-\kappa_+\) at the respective infinity, by \eqref{eq:first-integrals} and 	\eqref{eq:taylor}. Thus \(|q'/q|\le\Upsilon\) on each half-line, after increasing \(\Upsilon\). The positive one-sided values of \(q\) at zero have a finite ratio. Integrating the logarithmic derivative
	on each side, and accounting for this one ratio when crossing zero, proves \eqref{eq:q-comparability}. Comparing with the one-sided values at zero also gives \eqref{eq:q-tail-lower}.
\end{proof}

\subsection{The exponential bridge is pinned}
Fix \(\theta_0\in(v^{\mathrm L},v^{\mathrm R})\), and put \(A=\theta_0-v^{\mathrm L}>0\),
\(B=v^{\mathrm R}-\theta_0>0\). Consider precisely the exponential bridge
\begin{equation}\label{eq:exponential-bridge}
	u_0^\lambda=u_s,\qquad
	v_0^\lambda(x)=
	\begin{cases}
		v_s(x)+Ae^{\lambda x},&x<0,\\
		\theta_0,&x=0,\\
		v_s(x)-Be^{-\lambda x},&x>0.
	\end{cases}
\end{equation}
Equivalently, the bridge can be parameterized by \(A=(1-\rho)J_v\) and \(B=\rho J_v\), with \(0<\rho<1\).
It is continuous and strictly increasing, although its derivatives may have a corner at zero. Moreover,
\begin{equation}\label{eq:exp-initial-error}
	\|v_0^\lambda-v_s\|_2^2=\frac{A^2+B^2}{2\lambda}.
\end{equation}

\begin{theorem}[Global pinning of the exponential bridge]\label{thm:exp-pinning}
	Under Assumptions~\ref{ass:kinetics} and \ref{ass:balance}, there is
	\(\lambda_0\) such that for \(\lambda\ge\lambda_0\), with
	\(a_\lambda=2\log\lambda/\lambda\),
	\begin{equation}\label{eq:stationary-sandwich}
		W_s(x-a_\lambda)\le W^\lambda(x,t)
		\le W_s(x+a_\lambda)
		\qquad(x\in\R,\ t\ge0).
	\end{equation}
	Every level \(\theta\in(v^{\mathrm L},v^{\mathrm R})\) has a unique position and satisfies
	\begin{equation}\label{eq:pinning-position}
		|X_\theta^\lambda(t)|\le a_\lambda\qquad(t\ge0).
	\end{equation}
	In addition,
	\begin{equation}\label{eq:pinning-norm}
		\sup_{t\ge0}\left(\|u^\lambda(t)-u_s\|_\infty+
		\|v^\lambda(t)-v_s\|_2\right)
		\le \|u_s'\|_\infty a_\lambda+
		\sqrt2\,\bar v\sqrt{a_\lambda}.
	\end{equation}
	In particular, this family does not generate an unboundedly moving 	creeping front.
\end{theorem}
\begin{proof}
	It suffices to prove the initial trapping inequalities. Those for \(u_0^\lambda=u_s\) follow from monotonicity. Use the constants \(c,\Upsilon\) from Lemma~\ref{lem:stationary-q} and write \(a=a_\lambda\). For \(x<-a\),
	\[
	v_s(x+a)-v_s(x)=\int_x^{x+a}q(y)\dd y\ge ca e^{\Upsilon x}.
	\]
	Also
	\[
	Ae^{\lambda x}\le A e^{-(\lambda-\Upsilon)a}e^{\Upsilon x}.
	\]
	Since
	\[
	\frac{\max\{A,B\}\,e^{-(\lambda-\Upsilon)a_\lambda}}
	{c a_\lambda}\longrightarrow0,
	\]
	the upper trapping inequality holds for \(x<-a\) once \(\lambda\) is sufficiently large. For \(-a<x<0\), the upper stationary translate is on its right branch, so
	\[
	v_0^\lambda(x)\le v^{\mathrm L}+A=\theta_0
	<v^{\mathrm R}\le v_s(x+a).
	\]
	For \(x>0\), the same upper inequality follows from \(v_0^\lambda(x)\le v_s(x)\le v_s(x+a)\).
	
	For the lower inequality and \(x>a\),
	\[
	v_s(x)-v_s(x-a)=\int_{x-a}^xq(y)\dd y\ge ca e^{-\Upsilon x},
	\qquad
	Be^{-\lambda x}\le B e^{-(\lambda-\Upsilon)a}e^{-\Upsilon x}.
	\]
	The same choice of \(\lambda\) gives the lower bound there.
	For \(0<x<a\),
	\[
	v_0^\lambda(x)\ge v^{\mathrm R}-B=\theta_0
	>v^{\mathrm L}\ge v_s(x-a).
	\]
	For \(x<0\), it follows from \(v_0^\lambda(x)\ge v_s(x)\ge v_s(x-a)\). Values at the finitely many joining points are irrelevant to comparison. Thus the initial inequalities hold almost everywhere.
	
	The two translates of \(W_s\) are exact stationary mild solutions. Proposition~\ref{prop:wp} propagates their order for all time, proving \eqref{eq:stationary-sandwich}. Spatial strict monotonicity of \(v\)
	is preserved: for \(h>0\), its translated difference satisfies \(\partial_t(v(x+h,t)-v(x,t))\ge-D(v(x+h,t)-v(x,t))\), 	where \(D=\sup_\K|g_v|\), because the corresponding \(u\)-difference 	is nonnegative. The positive initial difference stays positive.
	Continuity of \(v\) follows from its ODE representation. Therefore each indicated level is unique. To the left of \(-a\), the upper stationary profile is below \(v^{\mathrm L}<\theta\); to the right
	of \(a\), the lower profile is above \(v^{\mathrm R}>\theta\). This proves \eqref{eq:pinning-position}. Finally use \eqref{eq:BV-translation} exactly as in Theorem~\ref{thm:order-stability}, now with the stationary reference, to get \eqref{eq:pinning-norm}.
\end{proof}

\subsection{Global pinning of Gaussian regularizations}
The same conclusion holds for the regularized data \eqref{eq:mollified-data}, with a sharper trapping width.

\begin{theorem}\label{thm:gaussian-pinning}
	For the Gaussian data \eqref{eq:mollified-data}, there is \(\lambda_0\) such that 	\eqref{eq:stationary-sandwich}--\eqref{eq:pinning-norm} hold for all \(\lambda\ge\lambda_0\), with
	\begin{equation}\label{eq:gaussian-width}
		a_\lambda=\frac{2\sqrt{\log\lambda}}{\lambda}.
	\end{equation}
	If \(\theta\in(v^{\mathrm L},v^{\mathrm R})\) differs from \(h_C(u_*)\), then for all sufficiently large \(\lambda\) its level position is monotone in time and has a finite limit as \(t\to\infty\).
\end{theorem}
\begin{proof}
	Let \(H\) be the Heaviside function and decompose \(v_s=b+J_vH\), where \(b\) is continuous and \(b'=q\) almost everywhere. The comparability \eqref{eq:q-comparability} gives
	\begin{align}\label{eq:continuous-part-bounds}
		|\eta_\lambda*b(x)-b(x)|&\le C_1\lambda^{-1}q(x),\notag\\
		b(x+a)-b(x)&\ge c_1 a q(x),\qquad
		b(x)-b(x-a)\ge c_1 a q(x),\quad 0<a\le1.
	\end{align}
	For the first inequality, bound \( |b(x-y/\lambda)-b(x)|\) by 	\(C_0q(x)|y|\lambda^{-1}e^{\Upsilon|y|/\lambda}\), and integrate against \(\eta(y)\). Its exponential moment is bounded for \(\lambda\ge1\). The other two inequalities follow by integrating \(q\) and taking \(c_1=C_0^{-1}e^{-\Upsilon}\).
	
	Put \(\Phi(z)=\int_{-\infty}^z\eta(y)\dd y\) and take \(a=a_\lambda\) as in \eqref{eq:gaussian-width}.
	For large \(\lambda\), \(a\le1\) and \(C_1/\lambda\le c_1a/2\). The upper comparison difference obeys
	\[
	\eta_\lambda*v_s(x)-v_s(x+a)
	\le-\tfrac12c_1a q(x)+J_v\bigl(\Phi(\lambda x)-H(x+a)\bigr).
	\]
	The last term is nonpositive for \(x>-a\). For \(x<-a\), write \(s=-x\ge a\). The Gaussian tail estimate for \(\lambda s\ge1\) and \eqref{eq:q-tail-lower} give
	\[
	\frac{J_v\Phi(-\lambda s)}{q(-s)}
	\le C e^{-\lambda^2s^2+\Upsilon s}
	\le C e^{-\lambda^2a^2+\Upsilon a}=o(a).
	\]
	The second inequality holds once \(2\lambda^2a>\Upsilon\); the last equality follows from \(\lambda^2a^2=4\log\lambda\). This proves the upper initial bound everywhere, almost everywhere.
	For the lower bound,
	\[
	\eta_\lambda*v_s(x)-v_s(x-a)
	\ge\tfrac12c_1a q(x)+J_v\bigl(\Phi(\lambda x)-H(x-a)\bigr).
	\]
	The last term is nonnegative for \(x<a\), and its negative part for \(x>a\) is estimated by the same Gaussian-tail calculation. Thus the lower bound also holds. The \(u\)-bounds are automatic.
	Comparison, strict monotonicity, and the bounded-variation translation identity prove the all-time conclusions as in Theorem~\ref{thm:exp-pinning}.
	
	At any level in the jump interval, stationary trapping gives
	\[
	u_s(-2a_\lambda)\le u^\lambda(X_\theta^\lambda(t),t)
	\le u_s(2a_\lambda).
	\]
	Both endpoints tend to \(u_*\) as \(\lambda\to\infty\), uniformly in \(t\). If \(\theta\ne h_C(u_*)\), then
	\(g(u_*,\theta)\ne0\), and its sign persists on this whole interval for sufficiently large \(\lambda\).
	The exact identity \eqref{eq:level-identity} and \(v_x^\lambda>0\) show that the level moves with one sign for all finite times. Its position is bounded by \(a_\lambda\), so it has a finite limit. No uniform positive lower bound on its speed is inferred.
\end{proof}

Theorems~\ref{thm:exp-pinning} and \ref{thm:gaussian-pinning} exclude the all-time hypotheses \eqref{eq:global-slope-hypotheses} for these families: those hypotheses would force unbounded logarithmic displacement, contradicting the stationary sandwich. They do not exclude every other possible initial class or every related degenerate model. In particular, the given-front stability result cannot serve as an existence argument for a creeping front in either trapped family.

\section{Discussion and open problems}\label{sec:discussion}
The order argument gives a complete orbital Lyapunov stability proof for a prescribed monotone front in a precisely specified topology. Its uniform mixed-norm bound uses monotonicity, the total variation of the nondiffusing profile, and heat-kernel smoothing of the diffusing component. When a creeping reference is given, the entire perturbed trajectory stays between its spatial translates and its level position follows the
reference with a bounded error. No derivative estimate for a moving layer is required by this argument.

Existence of a creeping reference remains a separate question. In the cooperative hysteretic model, the exponential interpolation of the stationary jump is trapped between two stationary translates for every time. The Gaussian interpolation admits a sharper stationary sandwich. For the Gaussian regularizations, levels away from the middle branch move monotonically but converge to finite positions. Thus the initial regularization families do not realize the unbounded motion required by a creeping-front construction. Comparison directly excludes unbounded displacement for these data.

Stationary stability has a different mechanism. The positive interface measure in \(\Lop u_s'\) makes the scalar quadratic form coercive, and the exact completion of a square yields coercivity for the coupled linearization. This produces exponential convergence for localized perturbations in the fixed-branch intersection norm. Translation-order trapping also provides all-time mixed-norm control for finite-amplitude
regularizations that are outside that small-supremum class.

Three questions remain. First, a stability theorem for every sufficiently small datum in a mixed-norm open neighborhood would need a mechanism that does not assume pointwise trapping. Second, constructing a genuinely
creeping solution in this model class would require an initial class outside the stationary sandwiches proved here, or a different structural mechanism. The results of this paper do not assert that every possible initial class is pinned. Third, asymptotic convergence to a unique translated stationary profile within the trapped classes requires more than the position and error bounds established here. The relation to nonzero-speed waves in the author's joint work \cite{HKMT,HZ,HG} and to the oscillatory regimes in \cite{Hou2026} also merits further analysis.

\section*{Statements and Declarations}

\subsection*{Competing Interests}

The author declares no competing interests.

\subsection*{Author Contributions}

L.~Hou conceived the study, developed the theoretical framework,
performed the mathematical analysis, and wrote the manuscript.
The author has read and approved the final manuscript.

\subsection*{Data Availability}
Data sharing is not applicable to this article, as no datasets were generated or analysed during the current study. All mathematical
derivations and proofs are contained in the manuscript.

\section*{Acknowledgements}

This work was funded by the Natural Science Foundation of Xinjiang
Uygur Autonomous Region (Grant No.~2024D01C228) and the Tianchi
Talents-Young Doctoral Program of Xinjiang Uygur Autonomous Region
(Grant No.~5105250184H).

\appendix
	
\section{Weak comparison principles}\label{app:comparison}
The statements below replace quotient-at-infinity arguments. Standard maximum-principle background can be found in \cite{GT,PW}.
	
	\begin{proposition}[Elliptic comparison]\label{prop:elliptic-comparison}
		Let \(\mu\in L^\infty(\R)\) and suppose
		\(\Phi[z]=\int(|z'|^2-\mu z^2)\dd x\) is coercive on \(H^1(\R)\).
		If \(z\in H^1(\R)\) and \(\Lop z\ge0\) in the weak sense, then
		\(z\ge0\) almost everywhere.
	\end{proposition}
	\begin{proof}
		The negative part \(z^-\) belongs to \(H^1\) and is an admissible
		nonnegative test function. Thus
		\[
		0\le\langle\Lop z,z^-\rangle=-\Phi[z^-]
		\le-c_0\|z^-\|_{H^1}^2.
		\]
		Hence \(z^-=0\). There is no assumption about attainment of an
		infimum at infinity, and no inference from a vanishing tail integral
		to compact support.
	\end{proof}
	
	\begin{proposition}[Parabolic comparison with drift]\label{prop:parabolic-comparison}
		Let \(\mu\in L^\infty(\R)\), \(b\in L^\infty(0,T)\), and
		\[
		z\in L^2(0,T;H^1(\R)),\qquad
		z_t\in L^2(0,T;H^{-1}(\R)).
		\]
		If
		\(z_t-z_{xx}-b(t)z_x-\mu(x)z\ge0\) weakly and
		\(z(0)\ge0\) in \(L^2\), then \(z(t)\ge0\) for all \(t\in[0,T]\).
	\end{proposition}
	\begin{proof}
		The stated regularity gives a continuous \(L^2\) representative and
		the negative-part chain rule. Testing with \(z^-\), using spatial
		cutoffs and then letting their supports expand, yields
		\[
		\frac12\frac{\mathrm d}{\mathrm dt}\|z^-\|_2^2+
		\|(z^-)_x\|_2^2\le\|\mu_+\|_\infty\|z^-\|_2^2.
		\]
		The drift contribution vanishes because \(b(t)\) is spatially
		constant and \(\int (z^-)_x z^-\dd x=0\).
		Gronwall's inequality and \(z^-(0)=0\) prove the result. Keeping drift
		inside this operator avoids presupposing any pointwise derivative
		bound for the unknown function.
	\end{proof}

\end{document}